\documentclass[11pt]{article}
\usepackage[a4paper,margin=2.5cm]{geometry}
\usepackage[T1]{fontenc}
\usepackage{lmodern}
\usepackage{amsmath,amssymb,amsthm}
\usepackage{mathtools}
\usepackage[shortlabels]{enumitem}
\usepackage{graphicx}
\usepackage{subcaption}
\usepackage{xcolor}
\usepackage{tikz}
\usetikzlibrary{angles,quotes}
\usepackage[colorlinks,allcolors=blue!60!black]{hyperref}
\usepackage[capitalise,noabbrev]{cleveref}
\usepackage{comment}

\usepackage{aliascnt}
\newcommand{\sharedthm}[2]{%
  \newaliascnt{#1}{theorem}\newtheorem{#1}[#1]{#2}\aliascntresetthe{#1}}
\theoremstyle{plain}
\newtheorem{theorem}{Theorem}
\sharedthm{lemma}{Lemma}
\sharedthm{corollary}{Corollary}
\sharedthm{proposition}{Proposition}
\sharedthm{conjecture}{Conjecture}
\theoremstyle{definition}
\sharedthm{definition}{Definition}
\sharedthm{example}{Example}
\theoremstyle{remark}
\sharedthm{remark}{Remark}

\crefname{theorem}{Theorem}{Theorems}
\crefname{lemma}{Lemma}{Lemmas}
\crefname{corollary}{Corollary}{Corollaries}
\crefname{proposition}{Proposition}{Propositions}
\crefname{conjecture}{Conjecture}{Conjectures}
\crefname{definition}{Definition}{Definitions}
\crefname{example}{Example}{Examples}
\crefname{remark}{Remark}{Remarks}

\definecolor{setfill}{HTML}{E1EAF3}   
\definecolor{setline}{HTML}{8BA3BE}
\definecolor{cplxfill}{HTML}{AFC4DA}  
\definecolor{cyclecol}{HTML}{2E4A6B}  
\definecolor{accent}{HTML}{B4593C}    

\newcommand{\R}{\mathbb{R}}
\newcommand{\F}{\mathbb{F}}
\newcommand{\Del}{\mathrm{Del}}
\newcommand{\Flood}{\mathrm{Flood}}
\newcommand{\Alpha}{\mathrm{Alpha}}
\newcommand{\conv}{\mathrm{conv}}
\newcommand{\rk}{\operatorname{rank}}
\newcommand{\relint}{\operatorname{relint}}
\newcommand{\diam}{\operatorname{diam}}

\title{Homology inference via the Flood complex with random landmarks}
\author{Francesco Conti\\ \small Independent researcher\\ \small\texttt{francesco.conti@phd.unipi.it}
  \and Eloy Mosig García\\ \small University of Pisa\\ \small\texttt{eloy.mosig@phd.unipi.it}
  \and Nicola Quercioli\\ \small ENEA, Bologna Research Center, and University of Bologna\\ \small\texttt{nicola.quercioli@enea.it}}
\date{18 December 2026}

\begin{document}
\maketitle

\begin{abstract}
The Flood complex, introduced by \cite{GPUHK} for computing the persistent homology of large point clouds, is a filtration of the Delaunay complex of a small set of landmarks, with filtration values that depend on the entire point cloud. We study its guarantees when the landmarks are drawn at random from the data. The probability that random landmarks cover the point cloud at a given scale is governed by the minimal mass of a ball of that scale, which leads to bounds on the number of landmarks needed. Once the landmarks cover the point cloud, the persistent Betti numbers of the Flood complex are bounded below by those of the point cloud in every degree, and above in degrees $0$ and $D-1$. When the data sample a set of positive reach, the homology of this set appears at a scale quadratic in the covering radius. 
Finally, we construct an open set of counterexamples to a conjecture of \cite{GPUHK}, showing that our upper bounds cannot hold in intermediate degrees for dimension $D\ge 3$.
\end{abstract}

\section{Introduction}
\label{sec:intro}

Persistent homology of the offset filtration of a point cloud $X\subset\R^D$, usually computed through its alpha filtration, can be expensive on large data sets. The Flood complex, introduced in \cite{GPUHK}, reduces the number of vertices by using a landmark set $L\subseteq X$, while retaining the information of the full point cloud $X$ in its filtration values. Its original guarantees are stability with respect to $X$ and, in the plane, a homotopy equivalence with the offsets when $L=X$ and a bound $2\delta_L$ on the bottleneck distance to $\Alpha(X)$, where $\delta_L$ is the covering radius of $X$ by $L$. The authors of \cite{GPUHK} conjecture that the homotopy equivalence holds in every dimension (\cref{conj:graf}). This raises two questions: if the landmarks are random, how many are needed to make $\delta_L$ small with high probability, and to what extent homology can then be inferred when $D\ge3$?

We study landmarks drawn independently from an arbitrary probability measure $\mu$ with full support on a finite point cloud $X$, not necessarily the uniform one. This problem has been tackled in~\cite{JMLR:v16:chazal15a,pmlr-v37-chazal15} for $(a,b)$-standard measures, and we recover their covering bound in our setting (\cref{prop:standard}). Our starting point is instead the quantity $m_\mu(\delta)$, the minimal mass of a closed ball of radius $\delta$ centred at a point of $X$. It gives two-sided bounds on the failure probability $q_n(\delta)=\mathbb P(\delta_L>\delta)$ and its exponential asymptotics, including the leading constant (\cref{thm:law}), as well as necessary and sufficient conditions on the number of landmarks for $q_n(\delta)$ to be arbitrarily small (\cref{cor:n}). This also makes the effect of the sampling law explicit: a measure that maximizes $m_\mu(\delta)$ is computed by a linear program, and on uneven data a nonuniform measure can require orders of magnitude fewer draws than the uniform one (\cref{rem:choice,ex:uniform}).

On the topological side, we compare persistent Betti numbers directly with those of the offsets of $X$, in every dimension. On the event $\{\delta_L\le\delta\}$, classes enter the Flood filtration with delay at most $\delta$ in every degree. Conversely, persistent Betti numbers are bounded from above with shift $\delta$ in degree $0$, and with no shift and no condition on $\delta_L$ in degree $D-1$ (\cref{thm:main}). For $D=2$ these are all the nontrivial degrees, and we recover the planar result of \cite{GPUHK} at the level of persistent Betti numbers. In intermediate degrees no such upper bound holds: we construct an explicit open set of quadruples in $\R^3$ such that, on a common nonempty interval of radii, the offset is contractible while the Flood complex is homeomorphic to a circle. This disproves \cref{conj:graf} in every dimension $D\ge3$ and shows that no upper bound in degree $1$ with a shift proportional to $\delta_L$ can hold. The construction also has a variant with proper landmark subsets, so the failure occurs when $\delta_L>0$ as well (\cref{ex:counter}). 
When $X$ samples a compact set $M$ of positive reach $\tau$, the homology of $M$ appears in the Flood complex at a scale linear in the covering radius $\varepsilon_X$ of $M$ by $X$ but quadratic in the covering radius $\varepsilon_L$ of $M$ by the landmarks, about $\varepsilon_X+\varepsilon_L^2/(2\tau)$ for small $\varepsilon_L/\tau$, and up to the scale $\tau$ its persistent Betti numbers in degrees $0$ and $D-1$ equal the Betti numbers of $M$ (\cref{thm:quadratic}). This also holds, with $\nu$ entering the scales, when $X$ lies within distance $\nu\le\varepsilon_L$ of $M$ instead of on $M$. Whether the persistent Betti numbers in intermediate degrees also coincide with those of $M$ in this range remains open. For $\Alpha(L)$, the corresponding scale is at least $\varepsilon_L$. \cite{GPUHK} observed this gain when $X$ is the unit circle~\cite[App.~C.3]{GPUHK}. Combined with the covering analysis, this yields homology inference with high probability and explicit numbers of landmarks (\cref{cor:quadratic}): for $(a,b)$-standard measures, and when $\varepsilon_X$ is small compared with $\sqrt{\tau\eta}$, the homology of $M$ appears within the scale $\eta$ with about $(\tau\eta)^{-b/2}$ landmarks for the Flood complex, against about $\eta^{-b}$ for $\Alpha(L)$, up to confidence and logarithmic factors.

Experiments on two curves and two surfaces support the theory (\cref{sec:experiments}). The observed numbers of landmarks lie between the necessary and sufficient thresholds of \cref{cor:n}, which are much tighter than the bound for standard measures. On data of uneven density, an optimized sampling measure keeps the number of landmarks nearly constant, while with the uniform measure it grows with the density ratio. The class of $M$ is born in the Flood complex below the quadratic bound of \cref{cor:quadratic}, and the Flood complex needs far fewer landmarks than $\Alpha(L)$, with a ratio of exponents close to the predicted value $2$.

\paragraph*{Related work.}
For large point clouds, the size of the complex is usually reduced by sparse approximations of the Vietoris--Rips filtration~\cite{Sheehy13}, by witness complexes on a set of landmarks~\cite{dSC04}, which are closest in spirit to the Flood complex, or by computing persistent homology on random subsamples, averaged over many draws~\cite{CM22, pmlr-v37-chazal15} or studied through its distribution~\cite{BGMP14,GM24}. A complex built on a subsample $L$ alone ignores $X\setminus L$, so features of $X$ at scales below $\delta_L$ can be lost. For homology inference, \cite{NSW08} showed that the union of balls centred at a dense sample of a submanifold of positive reach deformation retracts onto it, and bounded the number of random samples for which this holds with high probability. This was extended to Vietoris--Rips complexes~\cite{ATTALI2013448} and, with tight bounds, to sets of positive reach~\cite{attali_et_al:LIPIcs.SoCG.2024.11}, and \cite{JMLR:v16:chazal15a} give convergence rates for persistence diagrams of samples of standard measures. In these results the complex is built on the sample, and the scale at which the homology of $M$ appears is linear in the covering radius of $M$ by the sample. In the Flood complex, the complex is built on a second, smaller sample $L\subseteq X$, while $X$ enters only through the filtration values; the scale is then linear in $\varepsilon_X$ and quadratic in $\varepsilon_L$. Our proof of this fact uses a lemma of \cite{ATTALI2013448}.

Two concurrent preprints overlap with the deterministic part of this paper, and both also disprove \cref{conj:graf}. The authors of \cite{CO} study the case $L=X$: they prove that Flood persistence splits into Alpha persistence and the relative persistence of the pair, show that the additional intervals occur only in degrees $1,\dots,D-2$, control them through Delaunay fibers, and give a four-point counterexample in $\R^3$ to \cref{conj:graf}; they also extend the planar approximation bound for landmarks to every dimension, with an additional term. In \cite{GP}, the authors obtain, for general landmarks, kernel--cokernel bounds and induced matchings between persistence diagrams, proving an analogue of \cref{thm:main}, bottleneck bounds and a bound in degree $D-2$, as well as a version of \cref{thm:quadratic} for $C^{1,1}$ manifolds. We bound persistent Betti numbers directly, using minimum spanning trees in degree $0$. Our \cref{thm:quadratic} holds for every compact set of positive reach, and \cref{ex:counter} gives an explicit open neighborhood of counterexamples, with a uniform perturbation radius and scale interval, as well as a variant with $\delta_L>0$. The analysis of random landmarks, the optimization of the sampling measure and the resulting numbers of landmarks are specific to this paper.

\section{Background}
\label{sec:background}

Throughout, $\|\cdot\|$ is the Euclidean norm on $\R^D$, and $d(z,Y)=\inf_{y\in Y}\|z-y\|$ is the distance from a point $z$ to a set $Y\subseteq\R^D$. We write $B_r(y)$ and $\bar B_r(y)$ for the open and the closed ball of center $y$ and radius $r$, and $\conv$, $\relint$ and $\diam$ for the convex hull, the relative interior and the diameter. Homology is taken with coefficients in a field $\F$. For a finite $Y\subset\R^D$ and $r\ge0$, the \emph{$r$-offset} of $Y$ is the closed set $Y^r=\bigcup_{y\in Y}\bar B_r(y)=\{z\in\R^D:\ d(z,Y)\le r\}$.

\paragraph*{Persistent homology.}
We follow \cite{edelsbrunner2010computational}. A \emph{filtration} is a family of topological spaces $(K_t)_{t\ge0}$ with $K_s\subseteq K_t$ for $s\le t$. For a degree $i\ge0$ and $s\le r$, its \emph{persistent Betti number} is $\beta_i^{s,r}(K)=\rk\bigl(H_i(K_s)\to H_i(K_r)\bigr)$, where the map is induced by the inclusion. When the persistence module of $K$ decomposes into intervals $[b,d)$, $\beta_i^{s,r}(K)$ counts the intervals of degree $i$ that contain $[s,r]$. For a topological space $Y$, we write $\beta_i(Y)=\dim H_i(Y)$. For a finite $Y\subset\R^D$, we write $\beta_i^{s,r}(Y)$ for the persistent Betti numbers of the offset filtration $(Y^t)_{t\ge0}$.

A finite $Y\subset\R^D$ is in \emph{general position} if every subset of at most $D+1$ points is affinely independent and no $D+2$ points lie on a common sphere. The \emph{Voronoi cell} of $y\in Y$ is $V_Y(y)=\{z\in\R^D:\ \|z-y\|\le\|z-y'\|\ \text{for all } y'\in Y\}$, and the \emph{Delaunay complex} $\Del(Y)$ consists of all $\sigma\subseteq Y$ with $\bigcap_{y\in\sigma}V_Y(y)\neq\emptyset$. For $Y$ in general position, $\Del(Y)$ is a geometric simplicial complex whose polyhedron $|\Del(Y)|=\bigcup_{\sigma}\conv(\sigma)$ is $\conv(Y)$. The \emph{alpha complex} $\Alpha_r(Y)$ consists of all $\sigma\subseteq Y$ with $\bigcap_{y\in\sigma}\bigl(V_Y(y)\cap\bar B_r(y)\bigr)\neq\emptyset$. It is a subcomplex of $\Del(Y)$, and $Y^r$ deformation retracts onto $|\Alpha_r(Y)|$. Hence $\beta_i^{s,r}(Y)$ is also the persistent Betti number of the filtration $(|\Alpha_t(Y)|)_{t\ge0}$.

\paragraph*{Flood complex.}

\begin{definition}
Let $X\subset\R^D$ be a finite point cloud in general position, and let $L\subseteq X$ be nonempty and in general position as well. We call $L$ the set of \emph{landmarks}. For $r\ge0$, the \emph{Flood complex}~\cite{GPUHK} is
\[
  \Flood_r(X,L)\coloneqq \bigl\{\sigma\in\Del(L):\ \conv(\sigma)\subseteq X^r\bigr\}.
\]
\end{definition}

The complexes $\Flood_r(X,L)$ form a filtration of $\Del(L)$ by subcomplexes that contain every landmark as a vertex, and $|\Flood_r(X,L)|\subseteq X^r$. Their size is bounded by that of $\Del(L)$, while their filtration values depend on all of $X$. We write $\beta_i^{s,r}(\Flood(X,L))$ for the persistent Betti numbers of $(|\Flood_t(X,L)|)_{t\ge0}$. For every $r$, $\Alpha_r(L)\subseteq\Flood_r(X,L)$. The Flood filtration is bottleneck stable with respect to $X$ in every dimension. The \emph{covering radius} of $X$ by $L$ is $\delta_L\coloneqq\max_{x\in X}d(x,L)$, the smallest $\delta\ge0$ with $X\subseteq L^{\delta}$; in particular, $\delta_L=0$ if and only if $L=X$. For $D=2$, $|\Flood_r(X,X)|$ is homotopy equivalent to $X^r$, and the bottleneck distance between the diagrams of $\Alpha(X)$ and $\Flood(X,L)$ is at most $2\delta_L$.

\paragraph*{Standard measures.}
Let $Y\subseteq\R^D$, $a,b>0$ and $r_0\ge0$. A probability measure $\mu$ on $Y$ is \emph{$(a,b,r_0)$-standard} if $\mu\bigl(Y\cap B_r(y)\bigr)\ge\min\{1,a\,r^b\}$ for every $y\in Y$ and every $r>r_0$~\cite{pmlr-v37-chazal15}. For $r_0=0$ this is the $(a,b)$-standard assumption of~\cite{JMLR:v16:chazal15a}. On a finite $Y$, the parameter $r_0$ acts as a resolution: below the smallest distance between two points of $Y$, a ball centred at $y$ has mass $\mu(\{y\})$, so with $r_0=0$ the constant $a$ would depend on that distance.

\section{Covering radius of random landmarks}
\label{sec:covering}

In this section, we draw the landmarks at random from a probability measure $\mu$ on $X$, and we study the probability that they fail to cover $X$ at scale $\delta$. We show that this probability depends on $\mu$ only through the minimal mass of a ball of radius $\delta$. We bound it from above and below, and we derive how many landmarks suffice and how many are necessary. For standard measures, we recover the bound of Chazal et al.~\cite{JMLR:v16:chazal15a} in our setting, and we discuss how the choice of $\mu$ affects the number of landmarks.

Let $\mu$ be a probability measure on $X$ with \emph{full support}, that is, $p(x)=\mu(\{x\})>0$ for every $x\in X$, and let $N=|X|$. For $n\ge1$, the landmark set is $L=\{\ell_1,\dots,\ell_n\}$, where $\ell_1,\dots,\ell_n$ are independent draws from $\mu$, with repetition, so that $|L|\le n$. For $x\in X$ and $\delta\ge0$, let $N_\delta[x]\coloneqq X\cap\bar B_\delta(x)$.

\begin{definition}\label{def:mass}
The \emph{minimal mass} of $\mu$ at scale $\delta\ge0$ is $m_\mu(\delta)\coloneqq\min_{x\in X}\mu\bigl(N_\delta[x]\bigr)$.
\end{definition}

We write $q_n(\delta)\coloneqq\mathbb{P}(\delta_L>\delta)$ for the probability that $n$ landmarks do not cover $X$ at scale $\delta$. Full support gives $m_\mu(\delta)\ge\min_{x\in X}p(x)>0$. Since $L\subseteq X$, a point $x\in X$ satisfies $d(x,L)>\delta$ if and only if no landmark lies in $N_\delta[x]$.

\begin{theorem}\label{thm:law}
Let $\delta\ge0$, $n\ge1$ and $m=m_\mu(\delta)$.
\begin{enumerate}[(i)]
  \item $(1-m)^n\le q_n(\delta)\le N(1-m)^n$.
  \item If $m\neq1$, then $q_n(\delta)/(1-m)^n\to c_\delta$ as $n\to\infty$, where $c_\delta$ is the number of distinct sets among the $N_\delta[x]$, $x\in X$, of mass $m$.
\end{enumerate}
In particular, if $m\neq1$, then $-\frac1n\log q_n(\delta)\to-\log(1-m)$.
\end{theorem}

\begin{proof}
For $x\in X$, let $E_x\coloneqq\{L\cap N_\delta[x]=\emptyset\}$. Since the draws are independent, $\mathbb{P}(E_x)=\bigl(1-\mu(N_\delta[x])\bigr)^n$, and $\{\delta_L>\delta\}=\bigcup_{x\in X}E_x$.

(i) Let $x^*\in X$ with $\mu(N_\delta[x^*])=m$. Since $E_{x^*}\subseteq\{\delta_L>\delta\}$, we have $q_n(\delta)\ge\mathbb{P}(E_{x^*})=(1-m)^n$. Moreover,
\[
  q_n(\delta)\le\sum_{x\in X}\mathbb{P}(E_x)=\sum_{x\in X}\bigl(1-\mu(N_\delta[x])\bigr)^n\le\sum_{x\in X}(1-m)^n=N(1-m)^n.
\]

(ii) Let $A_1,\dots,A_K$ be the distinct sets among the $N_\delta[x]$, $x\in X$. Each of them has mass at least $m$, and $c=c_\delta$ of them have mass $m$. Since $\delta_L>\delta$ if and only if $L\cap A_i=\emptyset$ for some $i$,
\[
  q_n(\delta)\le\sum_{i=1}^K\bigl(1-\mu(A_i)\bigr)^n=c(1-m)^n+\sum_{\mu(A_i)>m}\bigl(1-\mu(A_i)\bigr)^n.
\]
Let $I\coloneqq\{i:\ \mu(A_i)=m\}$, which has $c$ elements. We have $\{\delta_L>\delta\}\supseteq\bigcup_{i\in I}\{L\cap A_i=\emptyset\}$, and $\{L\cap A_i=\emptyset\}\cap\{L\cap A_j=\emptyset\}=\{L\cap(A_i\cup A_j)=\emptyset\}$. By the second-degree Bonferroni inequality,
\[
  q_n(\delta)=\mathbb{P}\Bigl(\bigcup_{i}\{L\cap A_i=\emptyset\}\Bigr)\ge\mathbb{P}\Bigl(\bigcup_{i\in I}\{L\cap A_i=\emptyset\}\Bigr)\ge c(1-m)^n-\sum_{\substack{i<j\\ i,j\in I}}\bigl(1-\mu(A_i\cup A_j)\bigr)^n.
\]
We observe that $\mu(A_i\cup A_j)>m$ for $i\neq j$ in $I$: the two sets have the same mass and are distinct, so neither contains the other, and a point of $A_j\setminus A_i$ has positive mass by full support. Dividing by $(1-m)^n>0$,
\[
  c-\sum_{\substack{i<j\\ i,j\in I}}\Bigl(\frac{1-\mu(A_i\cup A_j)}{1-m}\Bigr)^n\ \le\ \frac{q_n(\delta)}{(1-m)^n}\ \le\ c+\sum_{\mu(A_i)>m}\Bigl(\frac{1-\mu(A_i)}{1-m}\Bigr)^n.
\]
Every base lies in $[0,1)$, so both sides tend to $c$, and the claim follows from the squeeze theorem. The last statement follows from (i).
\end{proof}

\begin{corollary}\label{cor:n}
Let $\alpha\in(0,1)$ and $m=m_\mu(\delta)\in(0,1)$. If $n\ge\frac1m\log\frac N\alpha$, then $q_n(\delta)\le\alpha$. Conversely, if $q_n(\delta)\le\alpha$, then $n\ge\frac{\log\alpha}{\log(1-m)}$.
\end{corollary}

\begin{proof}
From $n\ge\frac1m\log\frac N\alpha$ we get $mn\ge\log\frac N\alpha$, that is, $Ne^{-mn}\le\alpha$. By \cref{thm:law}(i) and $1-m\le e^{-m}$,
\[
  q_n(\delta)\le N(1-m)^n\le Ne^{-mn}\le\alpha.
\]
Conversely, \cref{thm:law}(i) gives $(1-m)^n\le q_n(\delta)\le\alpha$. Taking logarithms yields $n\log(1-m)\le\log\alpha$, and dividing by $\log(1-m)<0$ gives $n\ge\frac{\log\alpha}{\log(1-m)}$.
\end{proof}

\Cref{cor:n} gives the number of landmarks in terms of the minimal mass $m_\mu(\delta)$. To compare the Flood complex with the alpha complex of the landmarks, we need it in terms of the scale $\delta$. For standard measures, this is a result of Chazal, Glisse, Labru\`ere and Michel.

\begin{proposition}[{\cite[Theorem~3.3]{JMLR:v16:chazal15a}}]\label{prop:standard}
Let $\mu$ be $(a,b,r_0)$-standard on $X$. For every $\delta>4r_0$,
\[
  q_n(\delta)\le\frac{4^b}{a\,\delta^b}\exp\Bigl(-\frac{n\,a\,\delta^b}{2^b}\Bigr).
\]
\end{proposition}

Chazal et al.\ state this bound for the Hausdorff distance between the support of an $(a,b)$-standard measure and a sample of size $n$, with $2\varepsilon$ in place of $\delta$. Since $L\subseteq X$, this distance is $\delta_L$. Their assumption corresponds to $r_0=0$, which on a finite $X$ forces $a$ to depend on the smallest distance between two points of $X$. Their argument applies for every $\delta>4r_0$, and we give the proof in \cref{app:standard}.

\begin{remark}\label{rem:choice}
By \cref{thm:law}, the measure $\mu$ affects the number of landmarks only through the minimal mass $m_\mu(\delta)$: the larger $m_\mu(\delta)$, the fewer landmarks suffice. A measure that maximizes $m_\mu(\delta)$ is computed by a linear program. The uniform measure is close to this maximum when the balls $N_\delta[x]$ contain about the same number of points of $X$ (\cref{ex:grid}), and it can require many more landmarks when the density of $X$ is uneven (\cref{ex:uniform}).
\end{remark}

\begin{example}\label{ex:grid}
Let $X=\mathbb{Z}^2\cap[0,M]^2$ be a grid of $N$ points, and let $1\le\delta\le M/2$. Every ball $N_\delta[x]$ contains a quarter of a disc of radius $\delta$ centered at $x$ and lying in the square, and it is contained in the full disc, which is the union of four such quarters. Since all quarters contain the same number $k$ of grid points, $k\le|N_\delta[x]|\le4k$ for every $x\in X$. For every probability measure $\mu$ on $X$, each $y\in X$ lies in $|N_\delta[y]|\le4k$ of the balls, so $\sum_{x\in X}\mu(N_\delta[x])\le4k$ and $m_\mu(\delta)\le4k/N$. The uniform measure has $m_\mu(\delta)\ge k/N$, so it is optimal up to a factor $4$.
\end{example}

\begin{example}\label{ex:uniform}
Let $X$ consist of $N=10^6$ points: $N-1$ of them at pairwise distance at most $\delta$, and one point $x_0$ at distance greater than $\delta$ from all the others. With the uniform measure, covering fails whenever $x_0$ is not drawn, which happens with probability $(1-10^{-6})^n$, so $q_n(\delta)\le0.01$ requires $n\ge\log0.01/\log(1-10^{-6})\approx4.6\cdot10^6$. The measure that gives mass $1/2$ to $x_0$ and spreads the other $1/2$ uniformly over the remaining points has $\mu(N_\delta[x])=1/2$ for every $x\in X$. Covering then fails if and only if all draws avoid $x_0$ or all draws are $x_0$, so $q_n(\delta)=2^{1-n}$, and $n=8$ suffices.
\end{example}

\section{Persistent homology of the Flood complex}
\label{sec:offsets}

In this section, we compare the persistent homology of the Flood filtration with that of the offset filtration of $X$, for any finite $X$ in general position and any set of landmarks $L\subseteq X$. When $\delta_L\le\delta$, the classes of $X$ enter the Flood complex with a delay of at most $\delta$ in every degree, and in degrees $0$ and $D-1$ the persistent Betti numbers of the Flood complex are bounded from above by those of $X$, with a shift $\delta$ in degree $0$ and with no shift in degree $D-1$ (\cref{sec:general,sec:proof}). For $D\ge3$, the upper bound fails in degree $1$ (\cref{sec:intermediate}). When $X$ lies on a compact set of positive reach, the homology of this set appears in the Flood complex at a scale quadratic in the covering radius (\cref{sec:reach}). These statements are deterministic: when the landmarks are drawn at random, \cref{sec:covering} bounds the probability of the events on which they hold, and this gives the number of landmarks that the Flood complex needs.

\paragraph*{Relation to concurrent work.}
Some of the results of this section appear independently in two concurrent preprints, by Campos and Ott~\cite{CO} and by Graf and Pellizzoni~\cite{GP}. Graf and Pellizzoni obtain, among other results, the content of \cref{thm:main} and a version of \cref{thm:quadratic}. Their approach differs from ours: they bound the kernel and the cokernel of the map induced by the inclusion of the Flood complex into the offsets, and derive partial matchings between persistence diagrams, which also give bottleneck bounds and a bound in degree $D-2$. We bound persistent Betti numbers directly, and in degree $0$ we use minimum spanning trees. Their version of \cref{thm:quadratic} is stated for compact $C^{1,1}$ submanifolds without boundary, while ours holds for every compact set of positive reach, a strictly larger class that includes, for instance, compact convex sets.
Our scale $s_*=\varepsilon_X+\tau-\sqrt{\tau^2-\varepsilon_L^2}$ is slightly smaller than the scale $\varepsilon_X+\varepsilon_L^2/\tau$ of~\cite{GP}. Finally, \cref{conj:graf} was stated in~\cite{GPUHK} before all three works, and each of them gives a counterexample. We show that ours holds on an open set of configurations, so the failure of upper bounds in degree $1$ is not a degenerate phenomenon, and we give a variant with $\delta_L>0$.

\subsection{Comparison with the offsets}
\label{sec:general}

\begin{theorem}\label{thm:main}
Let $X\subset\R^D$ be finite and in general position, let $L\subseteq X$ be nonempty, and let $\delta\ge\delta_L$.
\begin{enumerate}[(a)]
  \item For every $i\ge0$ and every $\delta\le s\le r$, $\beta_i^{s-\delta,r}(X)\le\beta_i^{s,r}\bigl(\Flood(X,L)\bigr)$.
  \item For every $0\le s\le r-\delta$, $\beta_0^{s,r}\bigl(\Flood(X,L)\bigr)\le\beta_0^{s,r-\delta}(X)$.
  \item If $D\ge2$ and $L$ affinely spans $\R^D$, then for every $0\le s\le r$, $\beta_{D-1}^{s,r}\bigl(\Flood(X,L)\bigr)\le\beta_{D-1}^{s,r}(X)$.
\end{enumerate}
\end{theorem}

Part (c) does not involve $\delta_L$. Since $\beta_i^{s,r}$ is nondecreasing in $s$ and nonincreasing in $r$, for $\delta\le s\le r-\delta$ the three parts give
\begin{gather*}
  \beta_0^{s-\delta,r}(X)\le\beta_0^{s,r}\bigl(\Flood(X,L)\bigr)\le\beta_0^{s,r-\delta}(X),\\
  \beta_{D-1}^{s-\delta,r}(X)\le\beta_{D-1}^{s,r}\bigl(\Flood(X,L)\bigr)\le\beta_{D-1}^{s,r}(X),
\end{gather*}
the second if $L$ affinely spans $\R^D$. For $L=X$ we have $\delta_L=0$, so the persistent Betti numbers of $\Flood(X,X)$ are at least those of $X$ in every degree, and equal to them in degrees $0$ and $D-1$, the latter if $X$ affinely spans $\R^D$. For $D=2$, these are the only degrees in which $|\Flood_r(X,L)|$ and $X^r$ can have nonzero homology, and we recover, at the level of persistent Betti numbers, the homotopy equivalence between $|\Flood_r(X,X)|$ and $X^r$ of~\cite[Theorem~3]{GPUHK}.

When the landmarks are $n$ independent draws from a measure $\mu$ on $X$ with full support, as in \cref{sec:covering}, (a) and (b) hold with probability at least $1-q_n(\delta)\ge1-N\bigl(1-m_\mu(\delta)\bigr)^n$ by \cref{thm:law}. On the same event, the assumption of (c) holds as soon as $\delta<w(X)\coloneqq\min_H\max_{x\in X}d(x,H)$, where $H$ ranges over the affine hyperplanes of $\R^D$: if $L\subseteq H$, then $\delta_L\ge\max_{x\in X}d(x,H)\ge w(X)$.

\Cref{thm:main} makes no assumption on $X$. If $X$ samples a compact set $M$ with $\operatorname{reach}(M)\ge\tau>0$, and $\varepsilon_X$ is the covering radius of $M$ by $X$, then $M\subseteq X^{\varepsilon_X}$ and $X^r\subseteq M^r$, and $M$ is a deformation retract of $M^r$ for $r<\tau$. So \cref{thm:main}(a) shows that the Flood complex contains the homology of $M$ from the scale $\varepsilon_X+\delta_L$, which is linear in the covering radius. Under this hypothesis, \cref{thm:quadratic} in \cref{sec:reach} sharpens this scale to one quadratic in the covering radius. For scales below $\tau$, it also shows that the persistent Betti numbers of the Flood complex equal the Betti numbers of $M$ in degrees $0$ and $D-1$.

\subsection{Proof of \texorpdfstring{\cref{thm:main}}{the main theorem}}
\label{sec:proof}

The lower bound (a) follows by comparing the Flood complex with the alpha complex of the landmarks. The upper bounds (b) and (c) rely on two lemmas, which we prove first.

For (b), we observe that the polyhedron $|\Flood_r(X,L)|$ can have more components than $X^r$: two landmarks in the same component of $X^r$ need not be joined by edges of $\Del(L)$ whose convex hulls lie in $X^r$. In the proof of (b), we show that this does not happen for two landmarks in the same component of $X^{r-\delta}$. Since $\delta_L\le\delta$, we have $X^{r-\delta}\subseteq L^r$, so such landmarks are joined in a minimum spanning tree of $L$ by a path of edges of length at most $2r$, and \cref{lem:mst} shows that each of these edges belongs to $\Flood_r(X,L)$. Here a minimum spanning tree of $L$ is one of the complete graph on $L$, with the Euclidean lengths as weights.

\begin{lemma}\label{lem:mst}
Let $T$ be a minimum spanning tree of $L$. Every edge $\{\ell,\ell'\}$ of $T$ belongs to $\Del(L)$, and it belongs to $\Flood_r(X,L)$ for every $r\ge\|\ell-\ell'\|/2$.
\end{lemma}

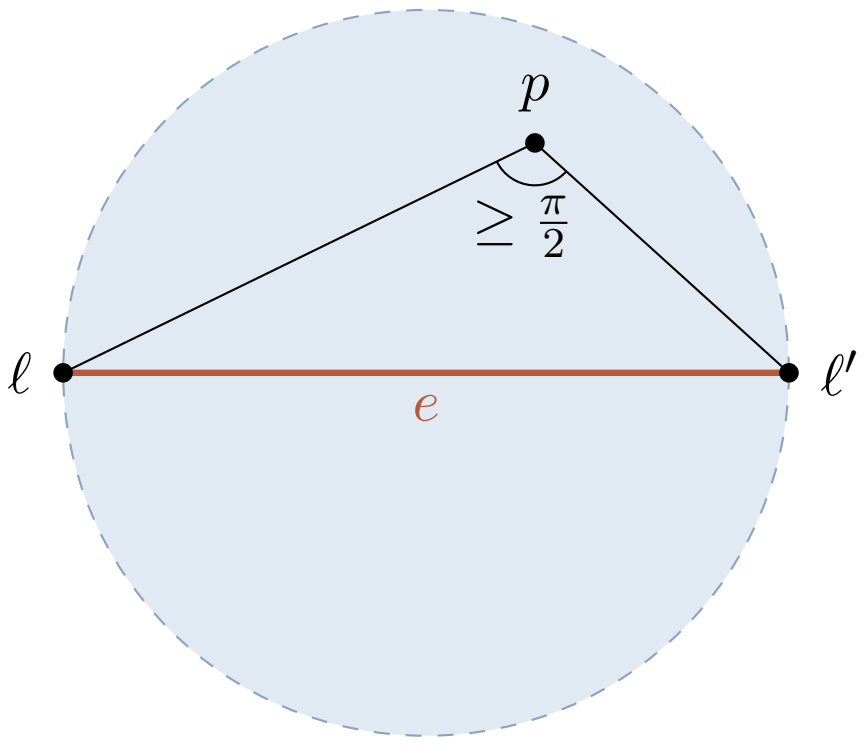
\begin{figure}[ht]
\centering
\begin{tikzpicture}[scale=1.6, dot/.style={circle, fill, inner sep=1.3pt}]
  \coordinate (l)  at (-1.5,0);
  \coordinate (lp) at (1.5,0);
  \coordinate (p)  at (0.45,0.95);
  \fill[setfill] (0,0) circle (1.5);
  \draw[dashed, setline] (0,0) circle (1.5);
  \draw[very thick, accent] (l) -- node[below] {$e$} (lp);
  \draw (l) -- (p) -- (lp);
  \pic[draw, angle radius=0.28cm, "$\ge\frac{\pi}{2}$", angle eccentricity=2] {angle = l--p--lp};
  \node[dot, label=left:$\ell$]   at (l)  {};
  \node[dot, label=right:$\ell'$] at (lp) {};
  \node[dot, label=above:$p$]     at (p)  {};
\end{tikzpicture}
\caption{If $p\in L\setminus\{\ell,\ell'\}$ lies in the closed ball with diameter $e=\{\ell,\ell'\}$, the angle at $p$ is at least $\pi/2$, so $\|p-\ell\|^2+\|p-\ell'\|^2\le\|\ell-\ell'\|^2$ and $\|p-\ell\|,\|p-\ell'\|<\|\ell-\ell'\|$. Then $e$ is the strict maximum on the cycle $\ell\,p\,\ell'$.}
\label{fig:mst}
\end{figure}

\begin{proof}
Let $m=(\ell+\ell')/2$ and $\rho=\|\ell-\ell'\|/2$. Assume that some $p\in L\setminus\{\ell,\ell'\}$ satisfies $\|p-m\|\le\rho$. By the parallelogram law, $\|p-\ell\|^2+\|p-\ell'\|^2=2\|p-m\|^2+2\rho^2\le\|\ell-\ell'\|^2$, and since $p\neq\ell,\ell'$, both $\|p-\ell\|$ and $\|p-\ell'\|$ are smaller than $\|\ell-\ell'\|$ (\cref{fig:mst}). Removing $\{\ell,\ell'\}$ from $T$ leaves two subtrees, one containing $\ell$ and one containing $\ell'$. Adding $\{p,\ell'\}$ if $p$ lies in the first, and $\{\ell,p\}$ otherwise, gives a spanning tree of smaller total length, a contradiction. Hence $\|p-m\|>\rho=\|\ell-m\|=\|\ell'-m\|$ for every $p\in L\setminus\{\ell,\ell'\}$, so $m\in V_L(\ell)\cap V_L(\ell')$ and $\{\ell,\ell'\}\in\Del(L)$. Every point of $\conv\{\ell,\ell'\}$ lies at distance at most $\rho$ from $\ell$ or from $\ell'$, so $\conv\{\ell,\ell'\}\subseteq L^\rho\subseteq X^r$ for $r\ge\rho$.
\end{proof}

For (c), since $|\Flood_s(X,L)|\subseteq X^s$, it suffices that the inclusion $|\Flood_r(X,L)|\subseteq X^r$ induces an injective map on $H_{D-1}$ for every $r$; this needs no condition on $\delta_L$. \Cref{lem:inj} proves this injectivity for any closed set $Y$ and the union $K$ of the simplices of a triangulation that are contained in $Y$. A $(D-1)$-cycle $z$ of $K$ bounds a $D$-chain $c$ in the triangulated polytope. If $z$ does not bound in $K$, then $c$ contains, with nonzero coefficient, a $D$-simplex $\sigma$ not contained in $Y$. A point $q$ in the interior of $\sigma$ and not in $Y$ lies in no other simplex, so $z$ represents a nonzero class in $H_{D-1}(\R^D\setminus\{q\})$, hence in $H_{D-1}(Y)$. The argument is specific to degree $D-1$: it uses that a $D$-chain is detected by its coefficient on the $D$-simplex that contains a given point, and \cref{sec:intermediate} shows that the injectivity fails in lower degrees.

\begin{lemma}\label{lem:inj}
Let $D\ge2$, let $T$ be a triangulation of a convex polytope $P\subset\R^D$ of dimension $D$, let $Y\subseteq\R^D$ be closed, and let $K$ be the union of the simplices of $T$ contained in $Y$. Then $H_{D-1}(K)\to H_{D-1}(Y)$ is injective.
\end{lemma}

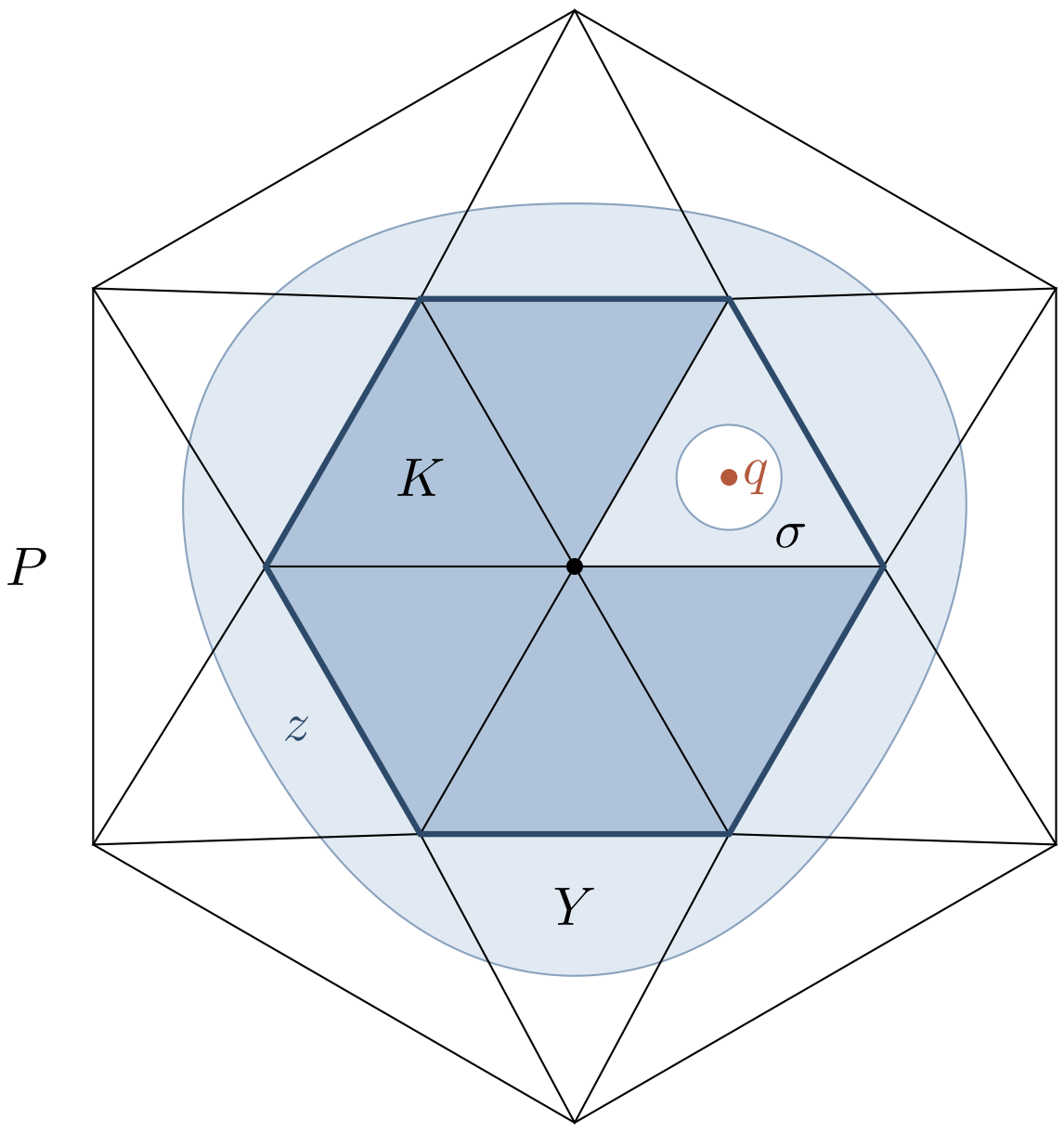
\begin{figure}[ht]
\centering
\begin{tikzpicture}[scale=1.1, dot/.style={circle, fill, inner sep=1.2pt}]
  \coordinate (O) at (0,0);
  \foreach \k in {0,...,5} {
    \coordinate (I\k) at ({60*\k}:2);
    \coordinate (Q\k) at ({30+60*\k}:3.6);
  }
  \fill[setfill, even odd rule]
    plot[domain=0:360, samples=120, smooth cycle] (\x:{2.5+0.15*sin(3*\x)})
    (1,0.577) circle (0.34);
  \draw[setline] plot[domain=0:360, samples=120, smooth cycle] (\x:{2.5+0.15*sin(3*\x)});
  \draw[setline] (1,0.577) circle (0.34);
  \foreach \k [evaluate=\k as \j using {int(mod(\k+1,6))}] in {1,...,5}
    \fill[cplxfill] (O) -- (I\k) -- (I\j) -- cycle;
  \foreach \k [evaluate=\k as \j using {int(mod(\k+1,6))}] in {0,...,5} {
    \draw[thin] (O) -- (I\k);
    \draw[thin] (I\k) -- (Q\k) -- (I\j);
    \draw[thin] (Q\k) -- (Q\j);
  }
  \draw[very thick, cyclecol] (I0) -- (I1) -- (I2) -- (I3) -- (I4) -- (I5) -- cycle;
  \node at (1.4,0.2) {$\sigma$};
  \node[dot, accent, label={[label distance=-3pt, accent]right:$q$}] at (1,0.577) {};
  \node[dot] at (O) {};
  \node at (-1,0.577) {$K$};
  \node[cyclecol] at (-1.8,-1.05) {$z$};
  \node at (0,-2.2) {$Y$};
  \node at (-3.55,0) {$P$};
\end{tikzpicture}
\caption{The proof of \cref{lem:inj} for $D=2$. The light region is $Y$, the dark triangles together with the edges of $\sigma$ belong to $K$, and the thick hexagon is a cycle $z$ of $K$. In $T$, $z=\partial c$, where $c$ is the sum of the six oriented triangles of the hexagon. The triangle $\sigma$ appears in $c$ with nonzero coefficient and is not contained in $Y$, so there is a point $q$ in the interior of $\sigma$ and not in $Y$. The point $q$ lies in no other simplex of $T$, so $[z]$ is a nonzero multiple of the generator of $H_1(\R^2\setminus\{q\})$. Since $K\subseteq Y\subseteq\R^2\setminus\{q\}$, $[z]\neq0$ in $H_1(Y)$.}
\label{fig:dual}
\end{figure}

\begin{proof}
Simplicial and singular homology agree on $K$, so let $z$ be a simplicial $(D-1)$-cycle of $K$ with $[z]\neq0$ in $H_{D-1}(K)$. Since $P$ is contractible and $D-1\ge1$, $z=\partial c$ for a simplicial $D$-chain $c=\sum_\tau c_\tau\,\tau$ of $T$. If every $D$-simplex $\tau$ with $c_\tau\neq0$ were contained in $Y$, then $z$ would be a boundary in $K$. Hence there is a $D$-simplex $\sigma\not\subseteq Y$ with $c_\sigma\neq0$. Since $Y$ is closed, $\sigma\setminus Y$ is a nonempty open subset of $\sigma$, so it contains a point $q$ of the interior of $\sigma$.

The point $q$ lies in no simplex of $T$ other than $\sigma$, and $\partial c=z$ is supported in $K\subseteq Y\subseteq\R^D\setminus\{q\}$. So $c$ is a relative cycle of $(\R^D,\R^D\setminus\{q\})$. The chain $c-c_\sigma\sigma$ is supported in the union of the other simplices of $T$, none of which contains $q$, so it vanishes in $H_D(\R^D,\R^D\setminus\{q\})$. Moreover, $(\sigma,\partial\sigma)\to(\R^D,\R^D\setminus\{q\})$ induces an isomorphism on $H_D$, so $[\sigma]$ generates $H_D(\R^D,\R^D\setminus\{q\})\cong\F$. Hence
\[
  [c]=c_\sigma[\sigma]\neq0\quad\text{in } H_D(\R^D,\R^D\setminus\{q\}).
\]
Since $\R^D$ is contractible and $D-1\ge1$, the connecting map $H_D(\R^D,\R^D\setminus\{q\})\to H_{D-1}(\R^D\setminus\{q\})$ is an isomorphism, and it sends $[c]$ to $[z]$. So $[z]\neq0$ in $H_{D-1}(\R^D\setminus\{q\})$, and, since $K\subseteq Y\subseteq\R^D\setminus\{q\}$, also in $H_{D-1}(Y)$.
\end{proof}

\begin{proof}[Proof of \cref{thm:main}]
(a) Let $\delta\le s\le r$. Since $\delta_L\le\delta$, the triangle inequality gives $X^{s-\delta}\subseteq L^s$. Let $\sigma\in\Alpha_s(L)$. Since $L^s$ deformation retracts onto $|\Alpha_s(L)|$, we have $\conv(\sigma)\subseteq|\Alpha_s(L)|\subseteq L^s\subseteq X^s$, so $\sigma\in\Flood_s(X,L)$. Let $\varrho\colon L^s\to|\Alpha_s(L)|$ be the deformation retraction of~\cite{Ede95}, and let $f\colon X^{s-\delta}\to X^r$ be the composite
\[
  X^{s-\delta}\subseteq L^s\xrightarrow{\ \varrho\ }|\Alpha_s(L)|\subseteq|\Flood_s(X,L)|\subseteq|\Flood_r(X,L)|\subseteq X^r.
\]
The homotopy from the identity of $L^s$ to $\varrho$ takes values in $L^s\subseteq X^s\subseteq X^r$, so, restricted to $X^{s-\delta}$, it connects the inclusion $X^{s-\delta}\subseteq X^r$ to $f$. Hence $H_i(X^{s-\delta})\to H_i(X^r)$ factors through $H_i(|\Flood_s(X,L)|)\to H_i(|\Flood_r(X,L)|)$, and its rank is at most the rank of this map.

(b) Let $0\le s\le r-\delta$. Every landmark is a vertex of $\Flood_0(X,L)\subseteq\Flood_s(X,L)$, and every component of $|\Flood_r(X,L)|$ contains a vertex, that is, a landmark. So the map from $H_0(|\Flood_s(X,L)|)$ to $H_0(|\Flood_r(X,L)|)$ is surjective, and $\beta_0^{s,r}(\Flood(X,L))$ is the number of components of $|\Flood_r(X,L)|$. Likewise, $X\subseteq X^s$ and every component of $X^{r-\delta}$ contains a point of $X$, so $\beta_0^{s,r-\delta}(X)$ is the number of components of $X^{r-\delta}$.

We claim that two landmarks $\ell,\ell'$ in the same component of $X^{r-\delta}$ lie in the same component of $|\Flood_r(X,L)|$. Since $X^{r-\delta}\subseteq L^r$, they lie in the same component of $L^r$. Two closed balls of radius $r$ meet if and only if their centres are at distance at most $2r$, so there is a sequence of landmarks from $\ell$ to $\ell'$ in which consecutive landmarks are at distance at most $2r$. Let $T$ be a minimum spanning tree of $L$. The path from $\ell$ to $\ell'$ in $T$ uses only edges of length at most $2r$: if it contained an edge $e$ of length greater than $2r$, removing $e$ from $T$ would separate $\ell$ from $\ell'$, some step of the sequence would join the two resulting subtrees, and replacing $e$ by this step would give a spanning tree of smaller total length. By \cref{lem:mst}, all edges of this path lie in $\Flood_r(X,L)$, which proves the claim.

Choose a landmark $\ell_C$ in each component $C$ of $|\Flood_r(X,L)|$, and send $C$ to the component of $X^{r-\delta}$ that contains $\ell_C$. If two components $C,C'$ have the same image, then $\ell_C$ and $\ell_{C'}$ lie in the same component of $X^{r-\delta}$, so $C=C'$ by the claim. Hence $|\Flood_r(X,L)|$ has at most as many components as $X^{r-\delta}$.

(c) Let $0\le s\le r$. Since $L$ is in general position and affinely spans $\R^D$, $\Del(L)$ triangulates the $D$-dimensional polytope $\conv(L)$. For every $t$, $|\Flood_t(X,L)|$ is the union of the simplices of $\Del(L)$ contained in $X^t$, and $X^t$ is closed. By \cref{lem:inj} with $T=\Del(L)$ and $Y=X^r$, the map $H_{D-1}(|\Flood_r(X,L)|)\to H_{D-1}(X^r)$ is injective. Composing with an injective map does not change the rank, so
\[
  \beta_{D-1}^{s,r}\bigl(\Flood(X,L)\bigr)=\rk\bigl(H_{D-1}(|\Flood_s(X,L)|)\to H_{D-1}(X^r)\bigr).
\]
Since $|\Flood_s(X,L)|\subseteq X^s$, this map factors through $H_{D-1}(X^s)\to H_{D-1}(X^r)$, so its rank is at most $\beta_{D-1}^{s,r}(X)$.
\end{proof}

\subsection{Intermediate degrees}
\label{sec:intermediate}

For $D\ge3$, \cref{thm:main} gives no upper bound in the degrees $1\le i\le D-2$. Graf et al.\ prove that $|\Flood_r(X,X)|$ is homotopy equivalent to $X^r$ for $D=2$~\cite[Theorem~3]{GPUHK}, and they conjecture that the same holds in higher dimensions. We disprove it in \cref{ex:counter}. Independently of us, \cite{CO} and \cite{GP} have also disproved this conjecture.

\begin{conjecture}[{\cite{GPUHK}}]\label{conj:graf}
Let $X\subset\R^D$ be finite and in general position. Then $|\Flood_r(X,X)|$ is homotopy equivalent to $X^r$ for every $r\ge0$.
\end{conjecture}

\Cref{conj:graf} would give $\beta_i^{s,r}(\Flood(X,X))=\beta_i^{s,r}(X)$ in every degree, which \cref{thm:main} proves only in degrees $0$ and $D-1$. More generally, one may ask whether \cref{thm:main}(b) extends to every degree, that is, whether $\beta_i^{s,r}(\Flood(X,L))\le\beta_i^{s,r-\delta}(X)$ whenever $\delta_L\le\delta$ and $0\le s\le r-\delta$. The following result answers both questions negatively on a whole open neighborhood of four-point configurations. We write $P_jP_k$ for the edge $\{P_j,P_k\}$.

\begin{proposition}[An open neighborhood of counterexamples]\label{ex:counter}
Let $X=\{P_0,P_1,P_2,P_3\}\subset\R^3$, where
\[
  P_0=(-5,0,0),\qquad P_1=(-1,2,0),\qquad
  P_2=(5,0,0),\qquad P_3=(1,0,2),
\]
and put $R\coloneqq\frac{5\sqrt{10}}6$. For $\frac52\le s\le r<R$, $\Flood_s(X,X)=\Flood_r(X,X)$, and this complex consists of the four vertices and the four edges $P_0P_1$, $P_1P_3$, $P_3P_2$, $P_2P_0$, so its polyhedron is a closed polygon homeomorphic to $S^1$, while $X^s$ and $X^r$ are contractible. Consequently,
\[
  \beta_1^{s,r}\bigl(\Flood(X,X)\bigr)=1>0=\beta_1^{s,r}(X).
\]
Moreover, let
\[
  \eta_0\coloneqq\frac14\Bigl(R-\frac52\Bigr)
   =\frac{5(\sqrt{10}-3)}{24},
\]
and, for $0<\eta<\eta_0$, let $\mathcal U_\eta\subseteq(\R^3)^4$ be the set of quadruples $(P_0',P_1',P_2',P_3')$ such that $\|P_j'-P_j\|<\eta$ for every $j$ and $\{P_0',P_1',P_2',P_3'\}$ is in general position. Then $\mathcal U_\eta$ is a nonempty open subset of $(\R^3)^4$ containing $(P_0,P_1,P_2,P_3)$, and for every $(P_0',P_1',P_2',P_3')\in\mathcal U_\eta$, with $X'\coloneqq\{P_0',P_1',P_2',P_3'\}$, and every
\[
  \frac52+2\eta\le s\le r<R-2\eta,
\]
$\Flood_s(X',X')=\Flood_r(X',X')$, and this complex consists of the four vertices and the four edges $P_0'P_1'$, $P_1'P_3'$, $P_3'P_2'$, $P_2'P_0'$, so its polyhedron is homeomorphic to $S^1$, while $X'^s$ and $X'^r$ are contractible. In particular, the displayed strict inequality between persistent Betti numbers holds throughout $\mathcal U_\eta$.
\end{proposition}

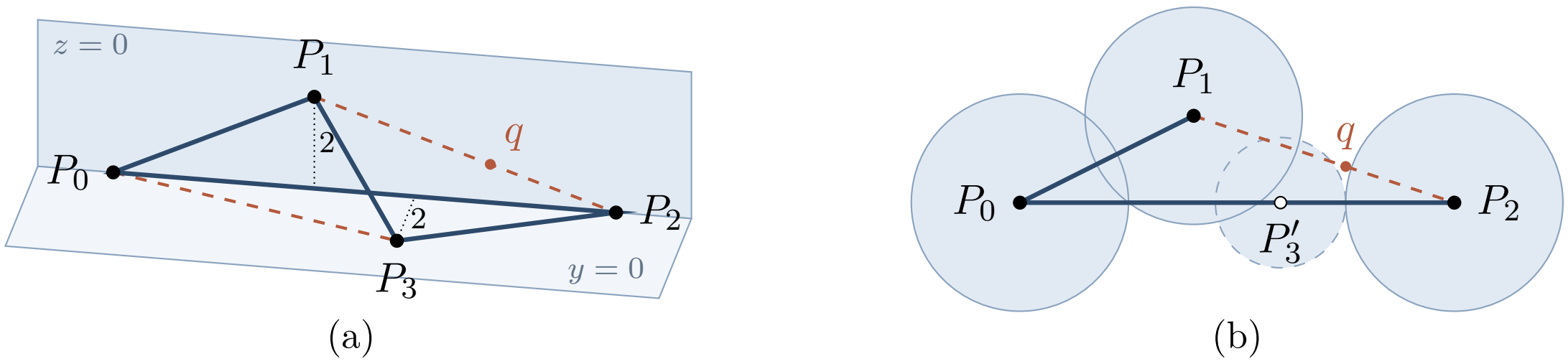
\begin{figure}[ht]
\centering
\begin{subfigure}{0.49\textwidth}
  \centering
  \begin{tikzpicture}[x={(0.463cm,-0.037cm)}, y={(0cm,0.422cm)}, z={(-0.083cm,-0.204cm)}, dot/.style={circle, fill, inner sep=1.3pt}]
    \coordinate (P0) at (-5,0,0);
    \coordinate (P1) at (-1,2,0);
    \coordinate (P2) at (5,0,0);
    \coordinate (P3) at (1,0,2);
    \coordinate (q)  at (2.5,0.8333,0);
    \filldraw[fill=setfill, draw=setline] (-6.5,0,0) -- (6.5,0,0) -- (6.5,3.2,0) -- (-6.5,3.2,0) -- cycle;
    \filldraw[fill=setfill!45!white, draw=setline] (-6.5,0,0) -- (6.5,0,0) -- (6.5,0,3.6) -- (-6.5,0,3.6) -- cycle;
    \node[setline!70!black, font=\scriptsize, anchor=north west] at (-6.5,3.2,0) {$z=0$};
    \node[setline!70!black, font=\scriptsize, anchor=south east] at (6.5,0,3.6) {$y=0$};
    \draw[densely dotted] (P1) -- node[right, font=\scriptsize, inner sep=1pt] {$2$} (-1,0,0);
    \draw[densely dotted] (P3) -- node[right, font=\scriptsize, inner sep=1pt] {$2$} (1,0,0);
    \draw[thick, dashed, accent] (P1) -- (P2);
    \draw[thick, dashed, accent] (P0) -- (P3);
    \draw[very thick, cyclecol] (P0) -- (P1) -- (P3) -- (P2) -- cycle;
    \node[dot, label=left:$P_0$]  at (P0)  {};
    \node[dot, label=above:$P_1$] at (P1)  {};
    \node[dot, label=right:$P_2$] at (P2)  {};
    \node[dot, label=below:$P_3$] at (P3)  {};
    \node[circle, fill=accent, inner sep=1pt, label={[accent, label distance=-2pt]above right:$q$}] at (q)  {};
  \end{tikzpicture}
  \caption{}
\end{subfigure}\hfill
\begin{subfigure}{0.49\textwidth}
  \centering
  \begin{tikzpicture}[scale=0.4, dot/.style={circle, fill, inner sep=1.3pt}]
    \fill[setfill] (-5,0) circle (2.5) (5,0) circle (2.5) (-1,2) circle (2.5) (1,0) circle (1.5);
    \draw[setline] (-5,0) circle (2.5) (5,0) circle (2.5) (-1,2) circle (2.5);
    \draw[setline, dashed] (1,0) circle (1.5);
    \draw[thick, dashed, accent] (-1,2) -- (5,0);
    \draw[very thick, cyclecol] (-5,0) -- (-1,2);
    \draw[very thick, cyclecol] (-5,0) -- (5,0);
    \node[dot, label=left:$P_0$]  at (-5,0)  {};
    \node[dot, label=above:$P_1$] at (-1,2)  {};
    \node[dot, label=right:$P_2$] at (5,0)  {};
    \node[circle, draw, fill=white, inner sep=1.1pt, label={[label distance=-1pt]below:$P_3'$}] at (1,0)  {};
    \node[circle, fill=accent, inner sep=1pt, label={[accent, label distance=-1pt]above:$q$}] at (2.5,0.8333)  {};
  \end{tikzpicture}
  \caption{}
\end{subfigure}
\caption{The configuration of \cref{ex:counter}. (a) The points $P_1$ and $P_3$ lie at distance $2$ from the line $P_0P_2$, in the orthogonal planes $z=0$ and $y=0$. For $\frac52\le r<\frac{5\sqrt{10}}6$, $\Flood_r(X,X)$ is the cycle $P_0P_1P_3P_2$ (solid), and the edges $P_1P_2$ and $P_0P_3$ (dashed) are not in it. (b) The section of $X^r$ by the plane $z=0$, for $r=\frac52$: the discs of radius $r$ centred at $P_0$, $P_1$, $P_2$, and the disc of radius $\sqrt{r^2-4}$ centred at the projection $P_3'$ of $P_3$ (dashed boundary). The discs cover $P_0P_2$, but not the point $q$ of $P_1P_2$.}
\label{fig:counter}
\end{figure}

\begin{proof}
We first consider the unperturbed configuration. The four points are affinely independent, so $X$ is in general position and $\Del(X)$ consists of all nonempty subsets of $X$. The points $P_0,P_1,P_2$ lie in the plane $z=0$, and $P_0,P_2,P_3$ in the plane $y=0$. These planes are orthogonal and meet along $P_0P_2$, with $P_1$ and $P_3$ at distance $2$ from this line, one in each plane (\cref{fig:counter}(a)).

\emph{The cycle belongs to $\Flood_s(X,X)$.} The edges $P_0P_1$, $P_1P_3$ and $P_3P_2$ have lengths $\sqrt{20}$, $\sqrt{12}$ and $\sqrt{20}$, at most $5\le2s$, and every point of a segment lies within half its length of an endpoint. For $P_0P_2$, a closed ball of radius $s$ whose centre lies at distance $h\le s$ from the $x$-axis meets that axis in an interval of half-length $\sqrt{s^2-h^2}$. Since $\sqrt{s^2-4}\ge\frac32$, the balls of radius $s$ centred at $P_0$, $P_1$, $P_3$ and $P_2$ contain, respectively, the intervals
\[
  [-5,-\tfrac52],\qquad [-\tfrac52,\tfrac12],\qquad
  [-\tfrac12,\tfrac52],\qquad [\tfrac52,5].
\]
These intervals cover $\conv(P_0P_2)$ (\cref{fig:counter}(b)).

\emph{No other simplex belongs to $\Flood_r(X,X)$.} The point
\[
  q=\frac5{12}P_1+\frac7{12}P_2
   =\Bigl(\frac52,\frac56,0\Bigr)
\]
of $P_1P_2$ satisfies
\[
  \|q-P_0\|^2=\frac{2050}{36},\qquad
  \|q-P_1\|^2=\frac{490}{36},\qquad
  \|q-P_2\|^2=\|q-P_3\|^2=\frac{250}{36}.
\]
So $d(q,X)=R>r$, and $P_1P_2\notin\Flood_r(X,X)$. The isometry $\varphi(x,y,z)=(-x,z,y)$ fixes $X$ and maps $P_1P_2$ onto $P_0P_3$, so $P_0P_3\notin\Flood_r(X,X)$ as well. Every triangle, and the tetrahedron, contains one of these two edges. Hence $\Flood_s(X,X)$ and $\Flood_r(X,X)$ consist precisely of the four vertices and four edges of the stated cycle.

\emph{The offsets are contractible.} The distances
\[
  \|P_0-P_2\|=10,\qquad
  \|P_0-P_3\|=\|P_1-P_2\|=2\sqrt{10}
\]
are greater than $2r$, so the corresponding balls are disjoint. The other three pairs of balls meet, since their centre distances are at most $\sqrt{20}<2s$. Every three balls contain a disjoint pair, so the nerve is the path $P_0P_1P_3P_2$. By the nerve lemma, $X^s$ and $X^r$ are contractible, and $H_1(|\Flood_s(X,X)|)\to H_1(|\Flood_r(X,X)|)$ is the identity of $\F$.

\emph{Perturbations.} Moving each point by less than $\eta$ moves $X$ and every $\conv(\sigma)$ by less than $\eta$ in Hausdorff distance. Pairwise distances and filtration values $\max_{p\in\conv(\sigma)}d(p,X)$ therefore change by at most $2\eta$. If $X'\in\mathcal U_\eta$ and $s,r$ lie in the stated interval, the four cycle edges still have filtration value at most $\frac52+2\eta\le s$, while the other two edges have filtration value greater than $R-2\eta>r$. The same higher faces therefore remain absent.

The three path edges have perturbed lengths at most $\sqrt{20}+2\eta<5+4\eta\le2s$, so the corresponding balls meet. For each of the other three pairs, the perturbed distance is greater than $2\sqrt{10}-2\eta$, whereas
\[
  2r<2R-4\eta<2\sqrt{10}-2\eta,
\]
so those balls remain disjoint. The offset nerve is again the same path. General position is an open condition on $(\R^3)^4$, so $\mathcal U_\eta$ is open, and it contains $(P_0,P_1,P_2,P_3)$.
\end{proof}

Since $\delta_L=0$ for the original configuration, no shift proportional to $\delta_L$ repairs the upper bound, as \cite{GP} also observe for their counterexample. The obstruction also occurs with proper landmarks. Augment $X$ by finitely many points, each within $\varepsilon<\eta_0$ of one of the $P_j$, and denote the resulting cloud in general position by $\widetilde X$. Keep $L=\{P_0,P_1,P_2,P_3\}$ as landmarks, with at least one added point, so that $\delta_L>0$. Taking $\delta=\varepsilon\ge\delta_L$, $s=\frac52$ and $r=s+2\varepsilon$, the same covering estimates give
\[
  \beta_1^{s,r}\bigl(\Flood(\widetilde X,L)\bigr)=1.
\]
At radius $r-\delta=s+\varepsilon$, the original midpoints of the three path edges are common points of the balls around the corresponding clusters. The \v{C}ech nerve is therefore obtained from the path $P_0P_1P_3P_2$ by replacing each vertex by a simplex and each edge by the join of two such simplices. It is contractible, and hence
\[
  \beta_1^{s,r-\delta}(\widetilde X)=0.
\]

\Cref{ex:counter} disproves \cref{conj:graf} and shows that \cref{thm:main}(b) does not extend to degree $1$, even with $\delta$ replaced by $\kappa\delta$. The same statement holds in every dimension $D\ge3$: embed the four points in a coordinate three-flat of $\R^D$ and apply the same perturbation estimates to arbitrary displacements in $\R^D$. The Delaunay complex remains the tetrahedron, and the filtration values and offset nerves are controlled exactly as above. The variant with $\delta_L>0$ extends in the same way.

For $D=3$, degree $1$ is the only degree not covered by \cref{thm:main}, so in $\R^3$ its upper bounds cover exactly the degrees in which upper bounds with a shift proportional to $\delta_L$ hold. For $D\ge4$, we do not know whether such bounds hold in the degrees $2\le i\le D-2$. A particularly consequential open question is whether, in the setting and scale range $s_*\le s\le r<\tau-\nu$ of \cref{thm:quadratic}, one has
\[
  \beta_i^{s,r}\bigl(\Flood(X,L)\bigr)\le\beta_i(M)
  \qquad(1\le i\le D-2).
\]
Together with \cref{thm:quadratic}(i), this would identify the persistent Betti numbers of the Flood complex with those of $M$ in every intermediate degree, and it is open already for $L=X$.

\subsection{Homology of the sampled set at quadratic scale}
\label{sec:reach}

\Cref{thm:main} compares the Flood complex with the offsets of $X$ at a shift linear in the covering radius $\delta_L$. In this subsection, we show that, when $X$ lies on a compact set $M$ of positive reach $\tau$, the Flood complex contains the homology of $M$ from a scale quadratic in the covering radius $\varepsilon_L$ of $M$ by the landmarks, and that in degrees $0$ and $D-1$ its persistent Betti numbers equal the Betti numbers of $M$ up to the scale $\tau$. Attali et al.~\cite{attali_et_al:LIPIcs.SoCG.2024.11} show that, if $\varepsilon_L\le(\sqrt2-1)\tau$, the union of balls $L^r$, and hence $\Alpha_r(L)$, has the homotopy type of $M$ for suitable radii $r$. A version of this result appears independently in~\cite{GP}. \Cref{thm:quadratic} holds for every compact set of positive reach. Our result, together with \cref{sec:covering}, gives the number of landmarks: to guarantee the homology of $M$ within the scale $\eta$, the Flood complex needs about $(\tau\eta)^{-b/2}$ landmarks, against about $\eta^{-b}$ for $\Alpha(L)$.

\begin{definition}
Let $M\subseteq\R^D$, and let $\mathrm{Unp}(M)$ be the set of points of $\R^D$ that have a unique nearest point in $M$. For $a\in M$, $\operatorname{reach}(M,a)$ is the supremum of the $r\ge0$ with $B_r(a)\subseteq\mathrm{Unp}(M)$, and the \emph{reach} of $M$ is $\operatorname{reach}(M)=\inf_{a\in M}\operatorname{reach}(M,a)$~\cite[Definition~4.1]{Fed59}.
\end{definition}

\begin{theorem}\label{thm:quadratic}
Let $M\subset\R^D$ be compact with $\operatorname{reach}(M)\ge\tau>0$, let $\nu\ge0$, let $X\subseteq M^\nu$ be finite and in general position, and let $L\subseteq X$ be nonempty. Let
\[
  \varepsilon_X\coloneqq\max_{p\in M}d(p,X),\qquad \varepsilon_L\coloneqq\max_{p\in M}d(p,L),
\]
assume $\varepsilon_L+\nu<\tau$ and $\nu\le\varepsilon_L$, and let $s_*\coloneqq\varepsilon_X+\nu+\tau-\sqrt{\tau^2-(\varepsilon_L+\nu)^2}$.
\begin{enumerate}[(i)]
  \item For every $i\ge0$ and every $s_*\le r<\tau-\nu$, $\beta_i^{s_*,r}\bigl(\Flood(X,L)\bigr)\ge\beta_i(M)$.
  \item For every $s_*\le r<\tau-\nu$, $|\Flood_r(X,L)|$ has exactly $\beta_0(M)$ connected components. In particular, $\beta_0^{s,r}\bigl(\Flood(X,L)\bigr)=\beta_0(M)$ for every $0\le s\le r$ with $s_*\le r<\tau-\nu$.
  \item If $L$ affinely spans $\R^D$, then $\beta_{D-1}^{s,r}\bigl(\Flood(X,L)\bigr)=\beta_{D-1}(M)$ for every $s\ge s_*$ and $s+\varepsilon_X+\nu\le r<\tau-\nu$.
\end{enumerate}
\end{theorem}

\begin{proof}
(i) For every $\ell\in L$, let $\pi(\ell)\in M$ be a point with $\|\ell-\pi(\ell)\|\le\nu$. Let $\sigma\in\Alpha_{\varepsilon_L}(L)$; then $\sigma\subseteq\bar B_{\varepsilon_L}(c)$ for some $c\in\R^D$, so $\pi(\sigma)\subseteq M\cap\bar B_{\varepsilon_L+\nu}(c)$. By~\cite{ATTALI2013448}, $\conv(\pi(\sigma))\subseteq M^{\tau-\sqrt{\tau^2-(\varepsilon_L+\nu)^2}}$. A point $\sum_j\lambda_j\ell_j$ of $\conv(\sigma)$ lies at distance at most $\nu$ from $\sum_j\lambda_j\pi(\ell_j)\in\conv(\pi(\sigma))$, so $\conv(\sigma)\subseteq M^{\nu+\tau-\sqrt{\tau^2-(\varepsilon_L+\nu)^2}}$, and by the triangle inequality $\conv(\sigma)\subseteq X^{\varepsilon_X+\nu+\tau-\sqrt{\tau^2-(\varepsilon_L+\nu)^2}}=X^{s_*}$, so $\sigma\in\Flood_{s_*}(X,L)$. Let $s_*\le r<\tau-\nu$, let $r'\coloneqq\max\{r+\nu,\varepsilon_L+\nu\}<\tau$, and let $f\colon M\to M^{r'}$ be the composite
\[
  M\subseteq L^{\varepsilon_L}\xrightarrow{\ \varrho\ }|\Alpha_{\varepsilon_L}(L)|\subseteq|\Flood_{s_*}(X,L)|\subseteq|\Flood_r(X,L)|\subseteq X^r\subseteq M^{r'},
\]
where $\varrho$ is the deformation retraction of~\cite{Ede95}. Since $M\subseteq L^{\varepsilon_L}$ and all maps after $\varrho$ are inclusions, $f(p)=\varrho(p)$ for every $p\in M$. The deformation retraction, restricted to $M$, takes values in $L^{\varepsilon_L}\subseteq M^{\varepsilon_L+\nu}\subseteq M^{r'}$ and connects the inclusion $M\subseteq M^{r'}$ to $f$. Since $r'<\tau$, $M$ is a deformation retract of $M^{r'}$~\cite{Fed59}, so $f$ induces isomorphisms in homology. Since $f$ factors through $H_i(|\Flood_{s_*}(X,L)|)\to H_i(|\Flood_r(X,L)|)$, and the rank of a composite is at most the rank of each factor, this map has rank at least $\beta_i(M)$.

(ii) By (i), $\dim H_0(|\Flood_r(X,L)|)\ge\beta_0^{s_*,r}(\Flood(X,L))\ge\beta_0(M)$. Conversely, every component of $|\Flood_r(X,L)|$ contains a vertex of some simplex, that is, a landmark. Let $\ell,\ell'$ be landmarks such that $\pi(\ell),\pi(\ell')$ lie in the same path component of $M$, and let $\gamma$ be a path in $M$ from $\pi(\ell)$ to $\pi(\ell')$. Since $\nu\le\varepsilon_L$, the segments from $\ell$ to $\pi(\ell)$ and from $\pi(\ell')$ to $\ell'$ lie in $L^\nu\subseteq L^{\varepsilon_L}$; let $\gamma'$ be the concatenation of the first segment, $\gamma$ and the second segment. Since $M\subseteq L^{\varepsilon_L}$, $\varrho\circ\gamma'$ is a path in $|\Alpha_{\varepsilon_L}(L)|\subseteq|\Flood_r(X,L)|$, and it joins $\ell$ to $\ell'$ because $\varrho$ fixes the vertices of $\Alpha_{\varepsilon_L}(L)$. Hence $\ell$ and $\ell'$ lie in the same component of $|\Flood_r(X,L)|$, and $|\Flood_r(X,L)|$ has at most $\beta_0(M)$ components. For the last statement, let $0\le s\le r$. Every landmark is a vertex of $\Flood_0(X,L)\subseteq\Flood_s(X,L)$, and every component of $|\Flood_r(X,L)|$ contains a landmark. So $H_0(|\Flood_s(X,L)|)\to H_0(|\Flood_r(X,L)|)$ is surjective, and its rank is $\beta_0(M)$.

(iii) For $D=1$, this is (ii), so let $D\geq 2$. Let $s\ge s_*$ and $s+\varepsilon_X+\nu\le r<\tau-\nu$. Then
\[
  \beta_{D-1}(M)\le\beta_{D-1}^{s_*,r}\bigl(\Flood(X,L)\bigr)\le\beta_{D-1}^{s,r}\bigl(\Flood(X,L)\bigr)\le\beta_{D-1}^{s,r}(X)\le\beta_{D-1}(M).
\]
The first inequality is (i), and the second holds because $\Flood_{s_*}(X,L)\subseteq\Flood_s(X,L)$. The third is \cref{thm:main}(c). The last holds because $X^s\subseteq M^{s+\nu}\subseteq X^r$ and $M$ is a deformation retract of $M^{s+\nu}$, since $s+\nu<\tau$~\cite{Fed59}.
\end{proof}

\begin{corollary}\label{cor:quadratic}
Let $M$, $X$, $\nu$ and $\varepsilon_X$ be as in \cref{thm:quadratic}, let the landmarks be drawn from $\mu$ as in \cref{sec:covering}, and let $\delta>0$ with $\varepsilon_X+\delta+\nu<\tau$ and $\nu\le\varepsilon_X$. With probability at least $1-q_n(\delta)$, (i)--(iii) of \cref{thm:quadratic} hold with $s_*$ replaced by
\[
  s_*(\delta)\coloneqq\varepsilon_X+\nu+\tau-\sqrt{\tau^2-(\varepsilon_X+\delta+\nu)^2}.
\]
\end{corollary}

\begin{proof}
The event $\{\delta_L\le\delta\}$ has probability $1-q_n(\delta)$. On this event, every point of $M$ lies at distance at most $\varepsilon_X$ from $X$, and every point of $X$ at distance at most $\delta$ from $L$, so $\varepsilon_L+\nu\le\varepsilon_X+\delta+\nu<\tau$ and $s_*\le s_*(\delta)$. Moreover $\nu\le\varepsilon_X\le\varepsilon_L$, since $L\subseteq X$. \Cref{thm:quadratic} applies, and its conclusions remain true with $s_*(\delta)$ in place of $s_*$: in (i), $\beta_i^{s,r}$ is nondecreasing in $s$, and in (ii) and (iii) the range of scales only shrinks.
\end{proof}

\Cref{cor:quadratic} gives the number of landmarks. For $\nu=0$, since $\tau-\sqrt{\tau^2-t^2}\le t^2/\tau$, we have $s_*(\delta)\le\varepsilon_X+(\varepsilon_X+\delta)^2/\tau$, so, if $\varepsilon_X<\sqrt{\tau\eta}$ and $\eta<\tau$, the Flood complex contains the homology of $M$ from the scale $\varepsilon_X+\eta$ as soon as $\delta=\sqrt{\tau\eta}-\varepsilon_X$. If $\mu$ is $(a,b,r_0)$-standard and $\delta>4r_0$, \cref{prop:standard} gives $q_n(\delta)\le\alpha$ for
\[
  n\ \ge\ \frac{2^b}{a\,\delta^b}\log\frac{4^b}{a\,\delta^b\,\alpha},
\]
that is, about $(\tau\eta)^{-b/2}$ landmarks when $\varepsilon_X$ is small compared with $\sqrt{\tau\eta}$. Since $M\subseteq L^r$ requires $r\ge\varepsilon_L$, a guarantee of this kind for $\Alpha(L)$ within the scale $\eta$ needs $\varepsilon_L\le\eta$, hence about $\eta^{-b}$ landmarks. The gap between the two scales already appears for a single edge between consecutive landmarks on the circle, as \cref{ex:circle} shows.

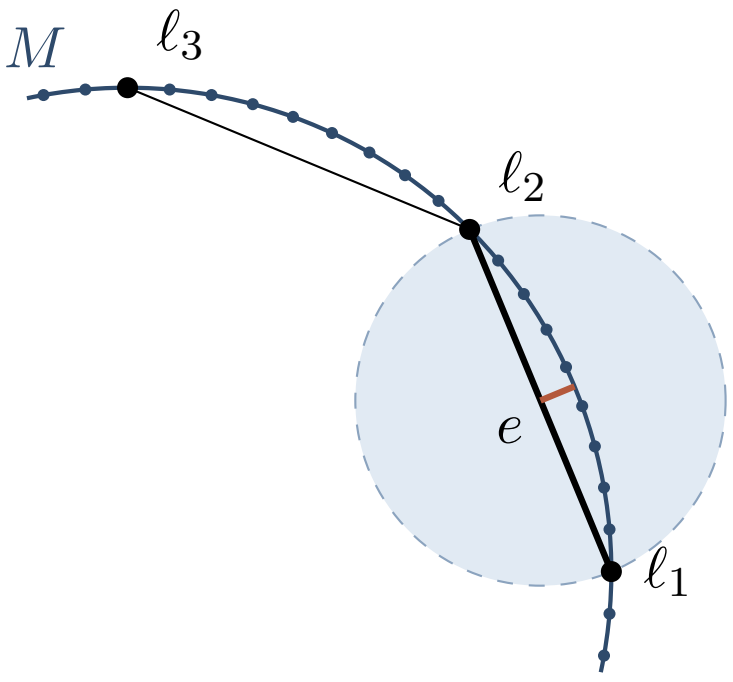
\begin{figure}[ht]
\centering
\begin{tikzpicture}[scale=3.2, dot/.style={circle, fill, inner sep=1.4pt}, xdot/.style={circle, fill=cyclecol, inner sep=0.8pt}]
  \fill[setfill] ({cos(22.5)*cos(22.5)},{cos(22.5)*sin(22.5)}) circle ({sin(22.5)});
  \draw[dashed, setline] ({cos(22.5)*cos(22.5)},{cos(22.5)*sin(22.5)}) circle ({sin(22.5)});
  \draw[cyclecol, thick] (-12:1) arc (-12:102:1);
  \node[cyclecol] at (100:1.1) {$M$};
  \foreach \t in {-10,-5,...,100} \node[xdot] at (\t:1) {};
  \draw (45:1) -- (90:1);
  \draw[very thick] (0:1) -- node[below left=-1pt] {$e$} (45:1);
  \draw[very thick, accent] (22.5:{cos(22.5)}) -- (22.5:1);
  \node[dot, label=right:$\ell_1$] at (0:1) {};
  \node[dot, label=above right:$\ell_2$] at (45:1) {};
  \node[dot, label=above right:$\ell_3$] at (90:1) {};
\end{tikzpicture}
\caption{The edge $e$ of \cref{ex:circle}. The small dots are points of $X$ and the large dots are landmarks. The dashed disc is the smallest disc containing $e$, of radius $\sin(\pi/8)$, and the thick red segment joins the midpoint of $e$ to $M$, with length $1-\cos(\pi/8)$.}
\label{fig:circle}
\end{figure}

\begin{example}\label{ex:circle}
Let $M$ be the unit circle in $\R^2$, so that $\tau=1$. Let $\ell_1,\dots,\ell_8$ be equally spaced points of $M$, let $0<\nu\le10^{-3}$, let $L=\{\ell_1',\dots,\ell_8'\}$ with $\|\ell_j'-\ell_j\|\le\nu$, and let $X$ be finite and in general position with $L\subseteq X\subseteq M^\nu$. Let $e$ be the edge between two consecutive landmarks (\cref{fig:circle}). It is an edge of $\conv(L)$, hence of $\Del(L)$, and no other landmark lies in the closed disc with diameter $e$, so $e$ enters $\Alpha(L)$ at half its length, within $\nu$ of $\sin(\pi/8)\approx0.383$. Its midpoint lies at distance at least $1-\cos(\pi/8)-\nu$ from $M$, so $e$ enters $\Flood(X,L)$ at a scale at least $1-\cos(\pi/8)-2\nu\approx0.076-2\nu$. Since $\varepsilon_L\le2\sin(\pi/16)+\nu\approx0.390+\nu$, the proof of \cref{thm:quadratic} shows that $e$ enters $\Flood(X,L)$ at a scale at most $s_*\le\varepsilon_X+\nu+1-\sqrt{1-(2\sin(\pi/16)+2\nu)^2}$, which tends to $\varepsilon_X+0.079$ as $\nu\to0$.
\end{example}

\section{Experiments}
\label{sec:experiments}

In this section, we compare the bounds of \cref{sec:covering,sec:reach} with the values observed on samples of two curves in $\R^2$ and two surfaces in $\R^3$: the unit circle and the ellipse with semi-axes $1$ and $1/2$, of reach $1$ and $1/4$, and the unit sphere and the torus with radii $1$ and $1/2$, of reach $1$ and $1/2$. Each of these manifolds $M$ has $\beta_{D-1}(M)=1$. For each manifold, we draw $X$ uniformly from $M$ with respect to arc length or area, we draw the landmarks independently from $X$, and we estimate $\varepsilon_X$ on a dense deterministic sample of $M$. On the circle and the sphere, every $D+2$ points of $M$ lie on a common sphere, so we move each point of $X$ by less than $\nu=10^{-9}$, uniformly in a ball of radius $\nu$; then $X\subseteq M^\nu$, $X$ is in general position with probability $1$, and $\nu<\varepsilon_X$, so \cref{cor:quadratic} applies. On the ellipse and the torus, $\nu=0$. We compute the Flood complex with flooder~\cite{GPUHK} and the alpha complex with GUDHI~\cite{gudhi:urm}. Code and results are available at \url{https://doi.org/10.5281/zenodo.25378851}.

In \cref{sec:exp-covering}, we compare the number of landmarks that cover $X$ at scale $\delta$ with the thresholds of \cref{cor:n} and \cref{prop:standard}, and in \cref{sec:exp-measure} we show how the choice of $\mu$ changes this number when the density of $X$ is uneven. In \cref{sec:exp-quadratic}, we compare the scale at which the class of $M$ is born in the Flood complex with the bound $s_*$ of \cref{thm:quadratic}, and we verify \cref{thm:quadratic}(iii) on the other bars in degree $D-1$. Finally, for a given scale $\eta$, we compare how many landmarks the Flood complex and $\Alpha(L)$ need for the class of $M$ to be born before $\eta$.

\subsection{Covering radius of random landmarks}
\label{sec:exp-covering}

For each of the four manifolds, we fix a sample $X$ of $N=5000$ points, and the uniform measure $\mu$ on $X$.
Let
\[
  \delta_{\min}\coloneqq\min\Bigl\{\delta\ge0:\ m_\mu(\delta)\ge\frac5N\Bigr\},\qquad
  \delta_{\max}\coloneqq\min\Bigl\{\delta\ge0:\ m_\mu(\delta)\ge\frac1{20}\Bigr\},
\]
the smallest scales at which every ball $N_\delta[x]$ contains at least $5$ and at least $N/20$ points of $X$, respectively. We take the eight scales $\delta_j\coloneqq\delta_{\min}(\delta_{\max}/\delta_{\min})^{(j-1)/7}$, $j=1,\dots,8$.
For a scale $\delta$, let $\ell_1,\ell_2,\dots$ be independent draws from $\mu$, let $L_n\coloneqq\{\ell_1,\dots,\ell_n\}$, and let $T_\delta\coloneqq\min\{n\ge1:\ \delta_{L_n}\le\delta\}$ be the number of draws needed to cover $X$ at scale $\delta$. Note that $\{T_\delta>n\}=\{\delta_{L_n}>\delta\}$, and thus $\mathbb{P}(T_\delta>n)=q_n(\delta)$. Hence the smallest number of landmarks that cover $X$ at scale $\delta$ with probability at least \textcolor{black}{$0.99$},
{\color{black}\[
  n_{\mathrm{cov}}(\delta)\coloneqq\min\{n\ge1:\ q_n(\delta)\le0.01\}=\min\{n\ge1:\ \mathbb{P}(T_\delta\le n)\ge0.99\},
\]
is the $99$th percentile of $T_\delta$. For each $\delta_j$, we draw $5000$ independent copies of $T_{\delta_j}$ and estimate $n_{\mathrm{cov}}(\delta_j)$ by their empirical $99$th percentile $\hat n_{\mathrm{cov}}(\delta_j)$.}

\begin{figure}[ht]
\centering
\begin{subfigure}{0.495\textwidth}
  \centering
  \includegraphics[width=\linewidth]{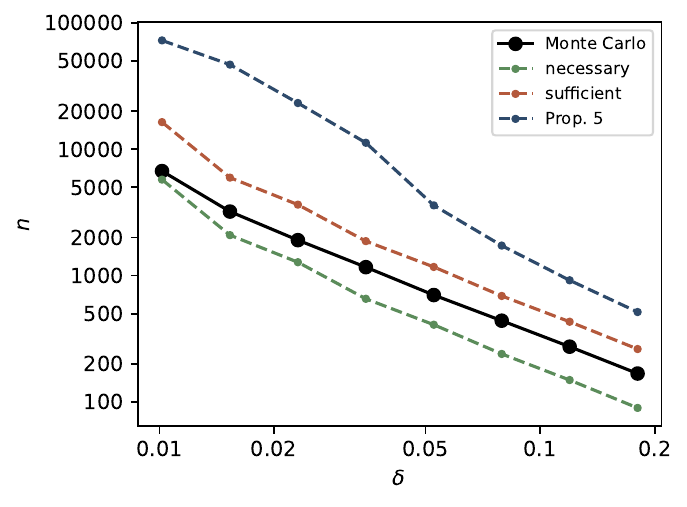}
  \caption{circle}
\end{subfigure}\hfill
\begin{subfigure}{0.495\textwidth}
  \centering
  \includegraphics[width=\linewidth]{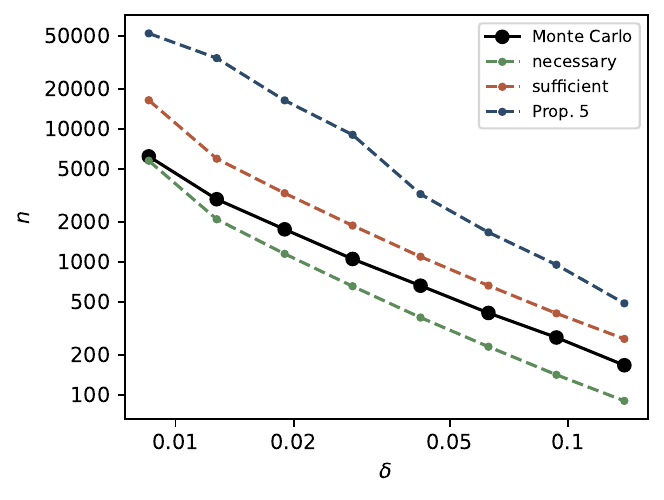}
  \caption{ellipse}
\end{subfigure}\\[2pt]
\begin{subfigure}{0.495\textwidth}
  \centering
  \includegraphics[width=\linewidth]{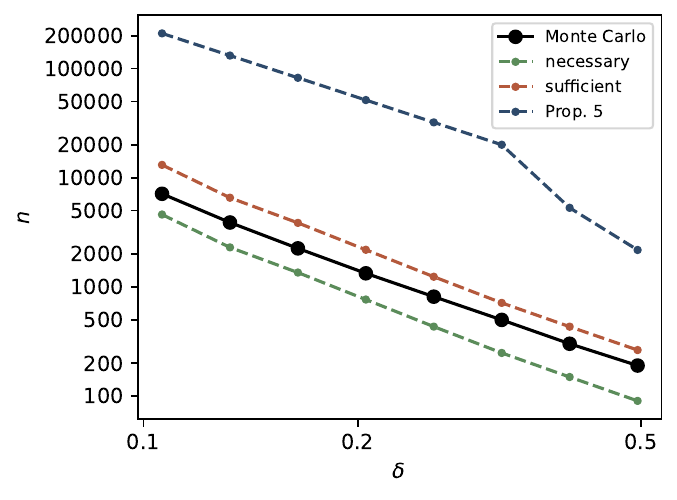}
  \caption{sphere}
\end{subfigure}\hfill
\begin{subfigure}{0.495\textwidth}
  \centering
  \includegraphics[width=\linewidth]{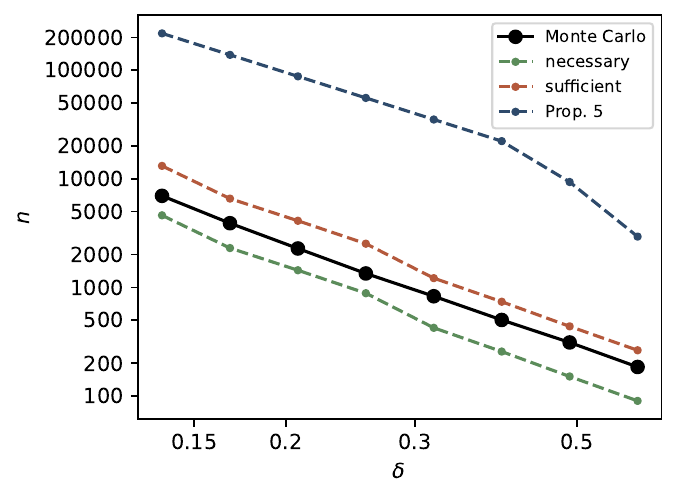}
  \caption{torus}
\end{subfigure}
\caption{Number of landmarks needed to cover $X$ at scale $\delta$ with probability at least \textcolor{black}{$0.99$}, for $N=5000$ and $\mu$ uniform on $X$: the Monte Carlo estimate \textcolor{black}{$\hat n_{\mathrm{cov}}(\delta)$}, the necessary and sufficient thresholds $n_{\mathrm{nec}}(\delta)$ and $n_{\mathrm{suf}}(\delta)$ of \cref{cor:n}, and the threshold $n_{\mathrm{std}}(\delta)$ of \cref{prop:standard}.}
\label{fig:covering}
\end{figure}

We compare \textcolor{black}{$\hat n_{\mathrm{cov}}(\delta)$} with three theoretical thresholds. By \cref{cor:n} \textcolor{black}{with $\alpha=0.01$, $n_{\mathrm{nec}}(\delta)\le n_{\mathrm{cov}}(\delta)\le\lceil n_{\mathrm{suf}}(\delta)\rceil$}, where
{\color{black}\[
  n_{\mathrm{nec}}(\delta)\coloneqq\frac{\log0.01}{\log\bigl(1-m_\mu(\delta)\bigr)},\qquad
  n_{\mathrm{suf}}(\delta)\coloneqq\frac1{m_\mu(\delta)}\log(100N).
\]}
By \cref{prop:standard}, if $\mu$ is $(a,b,r_0)$-standard and $\delta>4r_0$, then \textcolor{black}{$n_{\mathrm{cov}}(\delta)\le\lceil n_{\mathrm{std}}(\delta)\rceil$}, where
{\color{black}\[
  n_{\mathrm{std}}(\delta)\coloneqq\frac{2^b}{a\,\delta^b}\log\frac{100\cdot4^b}{a\,\delta^b}.
\]}
We take $b$ equal to the dimension of $M$, and, for each $\delta$, the largest $a$ for which $\mu$ is $(a,b,r_0)$-standard for some $r_0<\delta/4$, namely
\[
  a_\delta\coloneqq\min_{y\in X}\ \inf\Bigl\{\frac{\mu\bigl(X\cap B_r(y)\bigr)}{r^b}:\ r\ge\frac\delta4,\ \mu\bigl(X\cap B_r(y)\bigr)<1\Bigr\}.
\]
\Cref{fig:covering} shows \textcolor{black}{$\hat n_{\mathrm{cov}}$}, $n_{\mathrm{nec}}$, $n_{\mathrm{suf}}$ and $n_{\mathrm{std}}$ as functions of $\delta$.

For every considered manifold and $\delta_j$, we observe \textcolor{black}{$n_{\mathrm{nec}}(\delta_j)\le\hat n_{\mathrm{cov}}(\delta_j)\le n_{\mathrm{suf}}(\delta_j)$}, with
{\color{black}\[
  1.1\le\frac{\hat n_{\mathrm{cov}}(\delta_j)}{n_{\mathrm{nec}}(\delta_j)}\le2.1,\qquad 1.4\le\frac{n_{\mathrm{suf}}(\delta_j)}{\hat n_{\mathrm{cov}}(\delta_j)}\le2.6.
\]}
The ratio $n_{\mathrm{std}}(\delta_j)/n_{\mathrm{suf}}(\delta_j)$ lies between $1.8$ and $7.8$ on the curves, and between $8.3$ and $30$ on the surfaces.

\subsection{Effect of the measure on the number of landmarks}
\label{sec:exp-measure}

\begin{figure}[ht]
\centering
\includegraphics[width=0.6\textwidth]{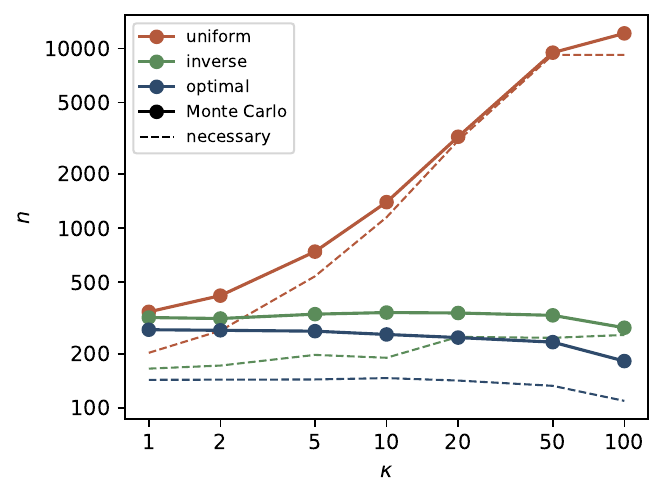}
\caption{{\color{black}$\hat n_{\mathrm{cov}}(\delta)$ (solid) and $n_{\mathrm{nec}}(\delta)$ of \cref{cor:n} (dashed) for $\delta=0.1$, as functions of the density ratio $\kappa$, for $\mu_{\mathrm{unif}}$, $\mu_{\mathrm{inv}}$ and $\mu_{\mathrm{opt}}$.}}
\label{fig:measure}
\end{figure}

{\color{black}Let $A$ be an arc of length $2\pi/3$ of the unit circle $M$. For $\kappa\in\{1,2,5,10,20,50,100\}$, we draw $N=2000$ points $X$ independently from the probability measure on $M$ whose density with respect to arc length is proportional to $\kappa$ on $A$ and to $1$ on $M\setminus A$. We fix $\delta=0.1$, and we compare three measures on $X$: the uniform measure $\mu_{\mathrm{unif}}$, the measure $\mu_{\mathrm{inv}}$ with $\mu_{\mathrm{inv}}(\{x\})\propto1/|N_\delta[x]|$, and $\mu_{\mathrm{opt}}\coloneqq0.99\,\mu^*+0.01\,\mu_{\mathrm{unif}}$, where $\mu^*$ maximizes $m_\mu(\delta)$ and is computed by a linear program (\cref{rem:choice}); the mixture ensures full support. For each measure, we compute $\hat n_{\mathrm{cov}}(\delta)$ and $n_{\mathrm{nec}}(\delta)$ as in \cref{sec:exp-covering}. \Cref{fig:measure} shows them as functions of $\kappa$.

With $\mu_{\mathrm{unif}}$, $\hat n_{\mathrm{cov}}(\delta)$ grows from $342$ for $\kappa=1$ to $12125$ for $\kappa=100$, while it lies between $182$ and $272$ with $\mu_{\mathrm{opt}}$ and between $279$ and $339$ with $\mu_{\mathrm{inv}}$. For every measure and every $\kappa$, $1.0\le\hat n_{\mathrm{cov}}(\delta)/n_{\mathrm{nec}}(\delta)\le1.9$.}

\subsection{Homology of the sampled set at quadratic scale}
\label{sec:exp-quadratic}

In this section, we compare the guarantees of \cref{sec:reach} with what we observe on samples of the four manifolds.

For each manifold, we take $N=20000$ for the circle, the ellipse and the sphere and $N=120000$ for the torus, which keeps the computation manageable and gives $\varepsilon_X/\tau\approx0.002$, $0.005$, $0.05$ and $0.05$. We draw $n$ landmarks uniformly and independently from $X$, as in \cref{sec:covering}, for $n$ in a geometric progression of ratio $\sqrt2$, so that the values of $n$ are evenly spaced on a logarithmic scale. The range of $n$, from $8$ to $256$ for the circle, from $8$ to $512$ for the ellipse, from $16$ to $512$ for the sphere and from $32$ to $4096$ for the torus, takes $\delta_L$ from about $\tau$ down to the values at which the class of $M$ is born in the Flood complex, at about $\varepsilon_X$. For each $n$, we draw $50$ sets of landmarks on the curves, and $20$ and $10$ on the sphere and the torus, where each Flood complex takes longer to compute.

\begin{figure}[ht]
\centering
\begin{subfigure}{0.495\textwidth}
  \centering
  \includegraphics[width=\linewidth]{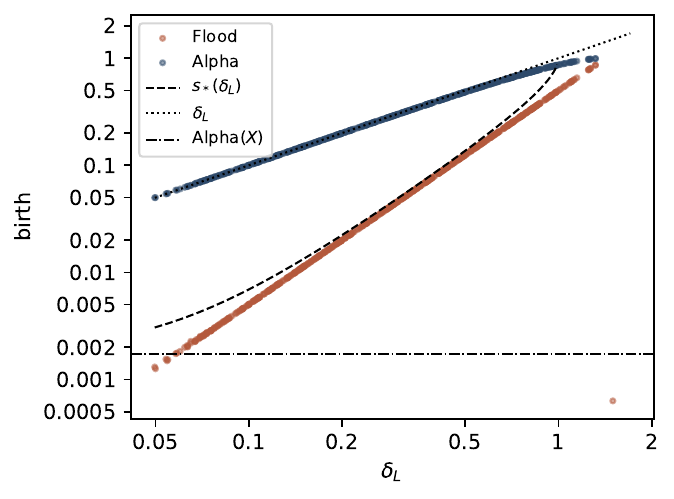}
  \caption{circle}
\end{subfigure}\hfill
\begin{subfigure}{0.495\textwidth}
  \centering
  \includegraphics[width=\linewidth]{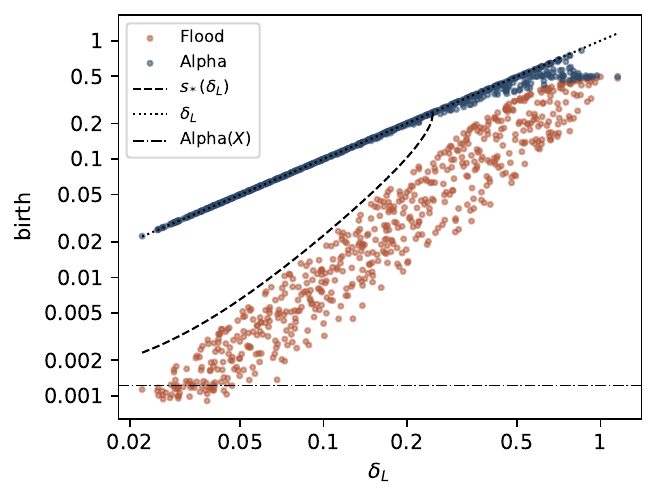}
  \caption{ellipse}
\end{subfigure}\\[2pt]
\begin{subfigure}{0.495\textwidth}
  \centering
  \includegraphics[width=\linewidth]{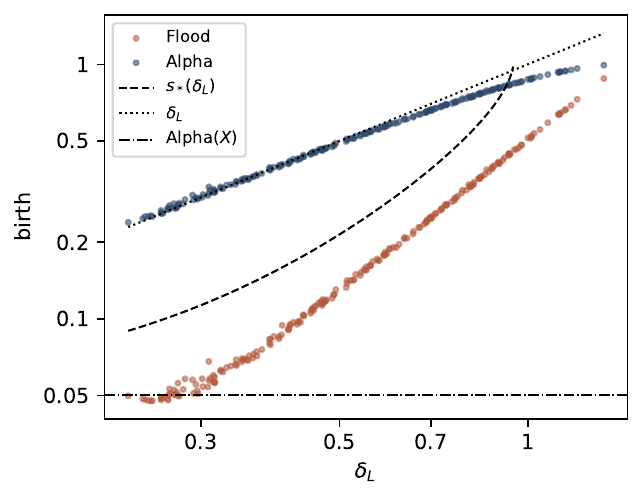}
  \caption{sphere}
\end{subfigure}\hfill
\begin{subfigure}{0.495\textwidth}
  \centering
  \includegraphics[width=\linewidth]{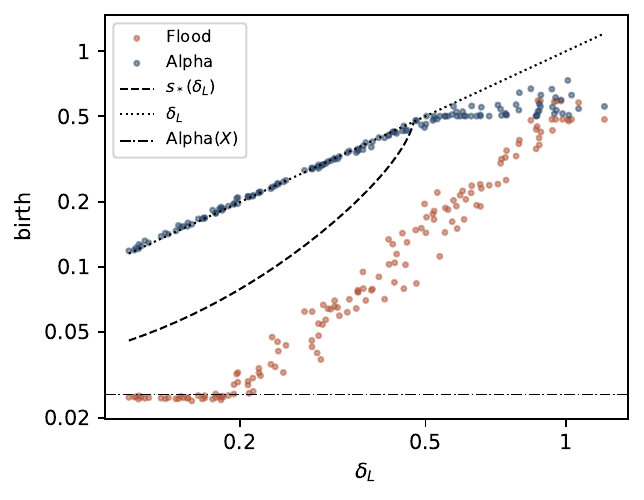}
  \caption{torus}
\end{subfigure}
\caption{Birth of the class of $M$ in the Flood complex and in $\Alpha(L)$ as a function of $\delta_L$, one point for each draw of the landmarks, with $s_*(\delta_L)$ of \cref{cor:quadratic}, $\delta_L$ and the birth of the class in $\Alpha(X)$.}
\label{fig:births}
\end{figure}

\Cref{fig:births} shows, for each draw, the birth of the longest bar in degree $D-1$, which is the class of $M$, in the Flood complex and in $\Alpha(L)$ as a function of $\delta_L$, together with $s_*(\delta_L)=\varepsilon_X+\nu+\tau-\sqrt{\tau^2-(\varepsilon_X+\delta_L+\nu)^2}$ of \cref{cor:quadratic}, $\delta_L$ and the birth of the class in $\Alpha(X)$. The births in $\Alpha(L)$ follow $\delta_L$, while those in the Flood complex grow quadratically in $\delta_L$ and never exceed $s_*(\delta_L)$. We observe that the bound is sharper on the circle and the sphere, where the reach is constant. Up to the approximation with which flooder computes the filtration values, the births in the Flood complex never go below the birth in $\Alpha(X)$, at about $\varepsilon_X$. For small $\delta_L$ they flatten at this value.

\begin{figure}[ht]
\centering
\includegraphics[width=0.6\textwidth]{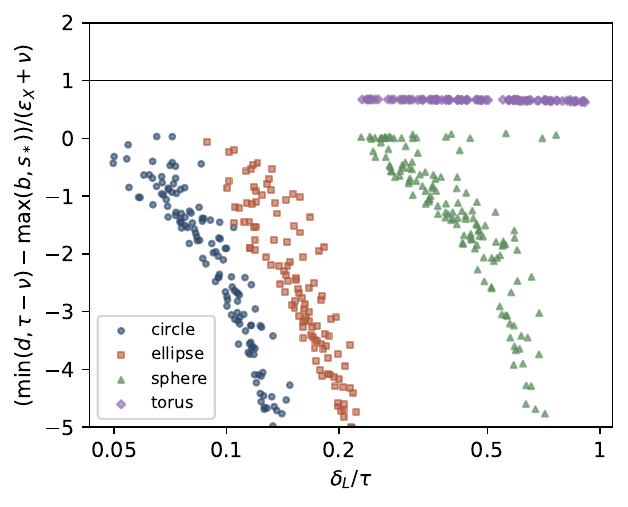}
\caption{Largest value of $\bigl(\min(d,\tau-\nu)-\max(b,s_*(\delta_L))\bigr)/(\varepsilon_X+\nu)$ over the bars $[b,d)$ in degree $D-1$ other than the class of $M$ with $b<\tau-\nu$, for each set of landmarks with such bars, as a function of $\delta_L/\tau$. The horizontal line is the bound $1$. For visualization purposes, values below $-5$ are not shown.}
\label{fig:excess}
\end{figure}

Let $[b,d)$ be a bar in degree $D-1$ other than the class of $M$, let $s=\max(b,s_*(\delta_L))$ and let $r=s+\varepsilon_X+\nu$. If $r<\tau-\nu$ and $d>r$, both this bar and the class of $M$ contain $[s,r]$, so $\beta_{D-1}^{s,r}(\Flood(X,L))\ge2$, against \cref{thm:quadratic}(iii). Hence
\[
  \min(d,\tau-\nu)\le\max\bigl(b,s_*(\delta_L)\bigr)+\varepsilon_X+\nu.
\]
\Cref{fig:excess} shows, for each set of landmarks with such bars, the largest value of $\bigl(\min(d,\tau-\nu)-\max(b,s_*(\delta_L))\bigr)/(\varepsilon_X+\nu)$ as a function of $\delta_L/\tau$, so as to bring the four manifolds to the same scale. This value never exceeds $1$.

\begin{figure}[ht]
\centering
\includegraphics[width=0.6\textwidth]{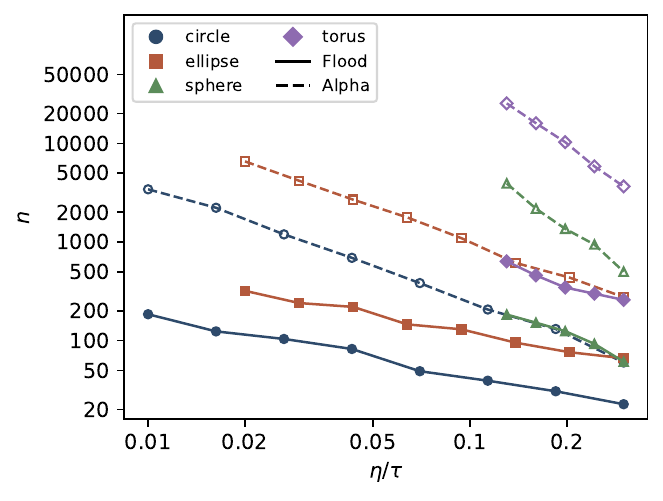}
\caption{Number of landmarks needed for the class of $M$ to be born before $\eta$ with probability at least $0.95$, as a function of $\eta/\tau$, for the Flood complex (solid) and $\Alpha(L)$ (dashed).}
\label{fig:required}
\end{figure}

Finally, for a scale $\eta$, we compare how many landmarks the Flood complex and $\Alpha(L)$ need for the class of $M$ to be born before $\eta$. Since the landmarks are random, we take the smallest $n$ for which this happens with probability at least $0.95$. As in \cref{sec:exp-covering}, we estimate it by a quantile, here the $0.95$-quantile of the birth over the $50$, $50$, $20$ and $10$ sets of landmarks drawn for each $n$, where a set of landmarks without the class counts as a birth at infinity. We take $\eta$ in a geometric progression up to $0.3\tau$, starting from $0.01\tau$ for the circle, $0.02\tau$ for the ellipse and $0.13\tau$ for the sphere and the torus, since the births in the Flood complex stay above about $\varepsilon_X$. \Cref{fig:required} shows this number as a function of $\eta/\tau$. By \cref{sec:reach}, it grows as $(\tau\eta)^{-b/2}$ for the Flood complex and as $\eta^{-b}$ for $\Alpha(L)$, where $b$ is the dimension of $M$. The exponent observed for $\Alpha(L)$ is $1.84$ to $2.19$ times the one observed for the Flood complex. On the torus, at $\eta=0.13\tau$, the Flood complex needs $636$ landmarks and $\Alpha(L)$ needs $25423$.

\section{Conclusions}
\label{sec:conclusions}

We studied the Flood complex with landmarks drawn at random from the point cloud through the minimal mass $m=m_\mu(\delta)$ of a ball of radius $\delta$ centred at a point of $X$. We obtain two-sided bounds on the probability that $n$ independent landmarks fail to cover $X$ at scale $\delta$, together with the exponential asymptotics and the leading constant (\cref{thm:law}). The sampling measure therefore affects the covering probability only through $m_\mu(\delta)$. The resulting necessary and sufficient numbers of landmarks (\cref{cor:n}) are explicit, and a measure maximizing $m_\mu(\delta)$ is computed by a linear program. On data of uneven density, this optimization can reduce dramatically the number of draws required in comparison with uniform sampling.

On the topological side, \cref{thm:main} gives lower bounds on the persistent Betti numbers of the Flood complex in every degree, and upper bounds in degrees $0$ and $D-1$. When $X$ samples a compact set $M$ of positive reach, \cref{thm:quadratic} holds without any smoothness assumption on $M$. The homology of $M$ appears from the scale
\[
  s_*=\varepsilon_X+\tau-\sqrt{\tau^2-\varepsilon_L^2}
  \le\varepsilon_X+\frac{\varepsilon_L^2}{\tau},
\]
which is linear in $\varepsilon_X$ and quadratic in $\varepsilon_L$. The quadratic term is asymptotic to $\varepsilon_L^2/(2\tau)$ as $\varepsilon_L/\tau\to0$, and in degrees $0$ and $D-1$ the persistent Betti numbers below $\tau$ agree with the Betti numbers of $M$. Combined with the covering analysis, this yields explicit high-probability guarantees for homology inference. For standard measures, and up to confidence and logarithmic factors, the Flood complex requires about $(\tau\eta)^{-b/2}$ landmarks to recover the homology of $M$ within scale $\eta$, against about $\eta^{-b}$ for $\Alpha(L)$.

Our counterexample analysis is likewise robust and explicit. \Cref{ex:counter} gives an open neighborhood of four-point configurations in $\R^3$ such that, on a common nonempty interval of radii, the offset is contractible while the Flood complex is a circle. This disproves \cref{conj:graf} in every dimension $D\ge3$ and rules out the corresponding upper bounds in degree $1$, also in a variant with $\delta_L>0$. The failure is therefore not an artifact of a degenerate configuration or restricted to the case $L=X$.

The experiments support all three aspects of the analysis. The necessary and sufficient covering thresholds bracket the observed numbers of landmarks, while optimized sampling measures remain effective as the density becomes increasingly uneven. The observed onset of the homology of $M$ follows the quadratic bound and stays well below the corresponding scale for $\Alpha(L)$. This translates into substantial savings: on the torus at $\eta=0.13\tau$, for example, the Flood complex required $636$ landmarks, compared with $25423$ for $\Alpha(L)$. In summary, with random landmarks the Flood complex contains the homology of a set of positive reach from a scale quadratic in the landmark covering radius, using far fewer landmarks than $\Alpha(L)$, and its persistent Betti numbers match those of the set in degrees $0$ and $D-1$. In intermediate degrees, upper bounds with a shift proportional to $\delta_L$ fail in general, and whether they hold at the scales of \cref{thm:quadratic} remains open.

\paragraph*{AI disclosure.}
During the preparation of this work, the authors used Claude Opus 5.5 for mathematical brainstorming, symbolic and numerical checks, and editorial revisions. The authors reviewed and verified the final arguments and text and take full responsibility for the content of the paper.

\bibliographystyle{plainurl}
\bibliography{bib}

\appendix

\section{Proof of \texorpdfstring{\cref{prop:standard}}{Proposition 5}}
\label{app:standard}

We follow the argument of Chazal et al.~\cite[Theorem~3.3]{JMLR:v16:chazal15a}, which bounds the probability of failure at scale $\delta$ by counting disjoint balls at a smaller scale.

\begin{lemma}\label{lem:twoscale}
For every $0<\eta\le\delta$,
\[
  q_n(\delta)\le\frac{\bigl(1-m_\mu(\delta-\eta)\bigr)^n}{m_\mu(\eta/2)}.
\]
\end{lemma}

\begin{proof}
Since $X$ is finite, there is a set $Z\subseteq X$ whose points are pairwise at distance greater than $\eta$ and such that every $x\in X$ lies at distance at most $\eta$ from some point of $Z$. The closed balls $\bar B_{\eta/2}(z)$, $z\in Z$, are pairwise disjoint, and each $N_{\eta/2}[z]$ has mass at least $m_\mu(\eta/2)$, so $|Z|\,m_\mu(\eta/2)\le1$. If $L$ meets $N_{\delta-\eta}[z]$ for every $z\in Z$, then every $x\in X$ lies at distance at most $\eta$ from some $z\in Z$, which lies at distance at most $\delta-\eta$ from a landmark, so $\delta_L\le\delta$. Hence
\[
  q_n(\delta)\le\sum_{z\in Z}\bigl(1-\mu(N_{\delta-\eta}[z])\bigr)^n\le|Z|\,\bigl(1-m_\mu(\delta-\eta)\bigr)^n\le\frac{\bigl(1-m_\mu(\delta-\eta)\bigr)^n}{m_\mu(\eta/2)}. \qedhere
\]
\end{proof}

\begin{proof}[Proof of \cref{prop:standard}]
We observe that $m_\mu(\rho)\ge\min\{1,a\,\rho^b\}$ for every $\rho>r_0$, since $N_\rho[x]\supseteq X\cap B_\rho(x)$. By \cref{lem:twoscale} with $\eta=\delta/2$,
\[
  q_n(\delta)\le\frac{\bigl(1-m_\mu(\delta/2)\bigr)^n}{m_\mu(\delta/4)}.
\]
In particular, the bound on $m_\mu$ holds for $\delta/2$ and $\delta/4$, since $\delta>4r_0$. If $a(\delta/2)^b\ge1$, then $m_\mu(\delta/2)=1$ and $q_n(\delta)=0$. Otherwise $a(\delta/4)^b\le a(\delta/2)^b<1$, so
\[
  m_\mu(\delta/2)\ge\min\{1,a(\delta/2)^b\}=\frac{a\,\delta^b}{2^b},\qquad m_\mu(\delta/4)\ge\min\{1,a(\delta/4)^b\}=\frac{a\,\delta^b}{4^b},
\]
and $1-t\le e^{-t}$ gives
\[
  q_n(\delta)\le\frac{4^b}{a\,\delta^b}\Bigl(1-\frac{a\,\delta^b}{2^b}\Bigr)^n\le\frac{4^b}{a\,\delta^b}\exp\Bigl(-\frac{n\,a\,\delta^b}{2^b}\Bigr). \qedhere
\]
\end{proof}

\end{document}